\documentclass[10pt]{article}
\usepackage[T1]{fontenc}
\usepackage{array}
\usepackage{amsmath,amsfonts,amsthm,mathrsfs,amssymb,bm}
\usepackage{cite}
\usepackage{graphicx,float}
\usepackage{subcaption}
\usepackage{placeins}
\usepackage{color}
\usepackage{indentfirst}
\usepackage{cases}
\usepackage{listings}
\usepackage{mathrsfs}
\usepackage[bookmarks=true]{hyperref}
\numberwithin{equation}{section}
\newcommand{\be}{\begin{eqnarray}}
\newcommand{\ben}{\begin{eqnarray*}}
\newcommand{\en}{\end{eqnarray}}
\newcommand{\enn}{\end{eqnarray*}}

\newcommand{\pa}{\partial}

\newtheorem{theorem}{Theorem}[section]
\newtheorem{lemma}[theorem]{Lemma}
\newtheorem{corollary}[theorem]{Corollary}

\newtheorem{remark}[theorem]{Remark}

\definecolor{r1}{rgb}{1.000,0.000,0.000}

\makeatletter
\newsavebox{\@brx}
\newcommand{\llangle}[1][]{%
  \savebox{\@brx}{$\m@th{#1\langle}$}%
  \mathopen{\copy\@brx\kern-0.5\wd\@brx\usebox{\@brx}}}
\newcommand{\rrangle}[1][]{%
  \savebox{\@brx}{$\m@th{#1\rangle}$}%
  \mathclose{\copy\@brx\kern-0.5\wd\@brx\usebox{\@brx}}}
\makeatother
\makeatletter

\newcommand{\Rmnum}[1]{\expandafter\@slowromancap\romannumeral #1@}
\makeatother

\allowdisplaybreaks[4]
\definecolor{rot}{rgb}{0.000,0.000,0.000}
\definecolor{rot1}{rgb}{0.000,0.000,0.000}
\begin{document}
\renewcommand{\theequation}{\arabic{section}.\arabic{equation}}
\begin{titlepage}
\title{Edge singularities and highly accurate BIE solver for open-arc scattering problems with biharmonic wave equation}
\author{
Yixuan X. Kong\thanks{School of Mathematical Science, University of Chinese Academy of Sciences; Academy of Mathematics and Systems Science, Chinese Academy of Sciences, Beijing, 100190, China. Email: {\tt kongxiangyixuan24@mails.ucas.ac.cn}},\; 
Tao Yin\thanks{State Key Laboratory of Mathematical Sciences and Institute of Computational Mathematics and Scientific/Engineering Computing, Academy of Mathematics and Systems Science, Chinese Academy of Sciences, Beijing 100190, China. Email: {\tt yintao@lsec.cc.ac.cn}}
    }
\date{}

\end{titlepage}
\maketitle

\begin{abstract}
This paper is devoted to studying the two-dimensional problem of biharmonic wave scattering by open arcs under Dirichlet boundary conditions and proposing a high-accuracy boundary integral equation (BIE) solver. A variational solution to the scattering problem is defined and the corresponding BIE is derived for its trace jumps across the open arc in appropriate Sobolev spaces. Uniqueness and existence of the solution are established, and asymptotic expansions of the endpoint singularities of the densities in BIE and domain solutions are proved by means of the Wiener–Hopf method for the associated pseudodifferential equations on the half-line. This further allows us to construct new weighted BIEs, which explicitly accounts for the edge singularity, with new unknown densities continuous up to the endpoints of the open arc. Utilizing a highly accurate Chebyshev-based rectangular-polar discretization scheme, numerical examples are presented to verify the theoretical results and demonstrate the accuracy and efficiency of the proposed methodology.

\end{abstract}

\section{Introduction}
\label{sec:1}
Wave scattering by open arcs in plate-like structures is of considerable interest in nondestructive testing and structural health monitoring, where defect-induced variations in the measured wave field provide information for damage detection and characterization \cite{F20,LYSY08}. In fact, the open-arc problems can be viewed as a limit case of the classical wave scattering by bounded obstacles with sufficiently small thickness~\cite{CKLM21}.  Within the Kirchhoff–Love approximation for homogeneous isotropic thin plates, the propagation and scattering of time-harmonic flexural waves are governed by a biharmonic wave equation \cite{NW94,NAH25}. In this paper, a boundary integral equation (BIE) method is employed to investigate such scattering by a smooth open arc under Dirichlet boundary conditions. Compared with volumetric discretization methods, such as finite element and finite difference methods \cite{ST98,LPRS10}, the BIE method offers the advantages of requiring discretization only of lower-dimensional boundaries and directly incorporating the radiation conditions at infinity, and has therefore been widely studied for the numerical solution of scattering problems \cite{BL12,BXY21,HW21}.

BIE methods for scattering problems involving open arcs
have been extensively studied~\cite{BL12,BXY21,HJU14,JPY24,LB15,XY22}. The classical work in~\cite{SW84,WS90} established a framework for single-layer and
hyper-singular formulations, together with an analysis of the regularity
of the integral-equation densities near the endpoints of the open arc. The analysis of open-arc singularities
was extended to broader classes of elliptic systems by~\cite{CD01,CDD03} in which asymptotic expansions of the
associated densities for smooth geometries and boundary data are derived. Consequently, smooth weighted
densities are obtained by factoring out the appropriate endpoint singularities. This regularity structure allows to introduce weighted single-layer and hypersingular
operators~\cite{BL12,LB15} and use a generalized open-arc Calder\'on relation to construct regularized second-kind formulations and spectrally accurate solvers. Open-arc problems for elastic wave scattering can be treated using analogous approaches, owing to similarities with Helmholtz problems in both their boundary integral structures and endpoint singularities~\cite{BXY21,BY20,KPY26,XY22}. A recent work in~\cite{ZYM26} studies the modeling and simulation of open membranes in Stokes flow which also faces the challenging edge singularities.

Compared with second-order open-arc problems, the development of BIE methods for biharmonic scattering presents additional theoretical and numerical difficulties. The derivation of an equivalent boundary integral formulation requires a careful treatment of the four boundary trace quantities associated with the displacement field $u$ and its derivatives $\partial_{\bm n}u$, $\Delta u$, and $\partial_{\bm n}\Delta u$, while the well-posedness analysis involves different product Sobolev spaces~\cite{CHW05}. More challenging still is the characterization and numerical treatment of the higher-order trace jump $[\![\partial_{\bm n}\Delta u]\!]$, which naturally belongs to the negative-order Sobolev space $\widetilde H^{-3/2}(\Gamma)$ and need not admit a classical pointwise representation on the open arc. Its contribution to the layer-potential representation must therefore be interpreted through a distributional duality pairing. Moreover, the local pseudodifferential equation associated with this density involves an operator of order $-3$, and the results of~\cite{CDD03} cannot be applied directly, necessitating a separate analysis of the endpoint singularities of the density.

To address these analytical difficulties, a variational formulation of the biharmonic open-arc scattering problem is developed by adapting the framework of~\cite{WS90}. The associated operator is shown to be Fredholm of index zero, so that the existence of a variational solution follows from uniqueness by the Fredholm alternative. Motivated by the recent work on biharmonic scattering by obstacles with closed boundaries~\cite{DL24}, we establish uniqueness using an analogous strategy. Specifically, the displacement field $u$ is decomposed into the sum of solutions of the Helmholtz and modified Helmholtz equations, and the exponential decay of the modified Helmholtz component is then combined with Rellich's lemma to complete the uniqueness proof.

To characterize the endpoint singularities, the Wiener--Hopf
method~\cite{E81} is employed to extend the analysis of
~\cite{CDD03} to the half-line model associated
with the pseudodifferential equation of order $-3$.
This extension yields asymptotic expansions of the higher-order
trace jumps in anisotropic Sobolev spaces. When applied to the biharmonic problem, these results identify $D_s[d^{-1/2}]$ as the leading singular structure of $[\![\partial_{\bm n}\Delta u]\!]$ in a neighborhood of each endpoint, where $d$ denotes the arclength distance to the endpoint and $D_s[\,\cdot\,]$ denotes distributional differentiation
with respect to the arclength parameter $s$. The details are presented in Sections~\ref{sec:3.2} and \ref{sec:4.1}. This singular structure allows the BIE to be recast in an
equivalent weighted form. Integration by parts in the
distributional sense transfers the tangential derivative
to the Green's function and the weighted density, leaving
integrable endpoint weights of order $d^{-1/2}$ in the
resulting boundary integrals. These integrals can then be evaluated by adapting the Chebyshev-based rectangular-polar quadrature of~\cite{BG20}. The resulting numerical scheme, detailed in Section~\ref{sec:4.2}, explicitly incorporates the derived endpoint singularities into the discretization and enables high-order computation of the scattered field.

The rest of this paper is organized as follows. Section~\ref{sec:2.1} introduces the biharmonic open-arc scattering problem and defines variational solutions, whose uniqueness is then established. An equivalent boundary integral equation is derived in Section~\ref{sec:2.2}. Section~\ref{sec:3.1} provides a proof of the well-posedness of the
scattering problem, while Section~\ref{sec:3.2} derives asymptotic expansions for both the boundary integral densities
and the total field near the endpoints of the open arc. The resulting expansions are used to construct the weighted boundary integral operators and equations in Section~\ref{sec:4.1}, for which a complete numerical scheme is subsequently developed in Section~\ref{sec:4.2}. Finally, Section~\ref{sec:5} presents a series of numerical experiments that demonstrate the high accuracy of the proposed method and verify the predicted singular expansions of the total field near the endpoints.

\section{Preliminaries}
\label{sec:2}
\subsection{Biharmonic wave scattering by an open-arc}
\label{sec:2.1}
Let $\Gamma$ be a bounded, orientable, smooth open arc in $\mathbb{R}^2$, and let \(\bm t\) and \(\bm n\) denote the unit tangent and normal vectors on \(\Gamma\), respectively, consistent with the chosen orientation.  
 The plate is assumed to be made of a homogeneous and isotropic elastic medium in $\Omega_{\Gamma}:=\mathbb{R}^2 \setminus \overline{\Gamma}$. Suppressing the time-harmonic dependence $e^{-i \omega t}$ with $\omega>0$ being the frequency, the displacement field $u$ is a solution of the biharmonic equation \cite{GGS10, MMMP09}
\be
\label{navier1}
\Delta^2 u -k^4 u=0, \quad \mbox{in} \quad \Omega_{\Gamma},
\en
with the Dirichlet boundary conditions
\be
\label{bc}
u=u_D, \quad \pa_{\bm n}u=u_N,  \quad \mbox{on}\quad \Gamma.
\en
Here $k>0$ denotes the wavenumber. 
In addition, $u$ and $\Delta u$ satisfy the Sommerfeld radiation conditions
\be
\label{rad1}
\lim_{r\to +\infty} r^{1/2}(\pa_r u -iku)=0,\quad \lim_{r \to +\infty}r^{1/2} (\pa_r \Delta u-ik\Delta u)=0,\quad r=|\bm x|.
\en

\begin{figure}[ht]
  \centering
  \includegraphics[trim=0 13bp 0 7bp,clip,scale=0.15]{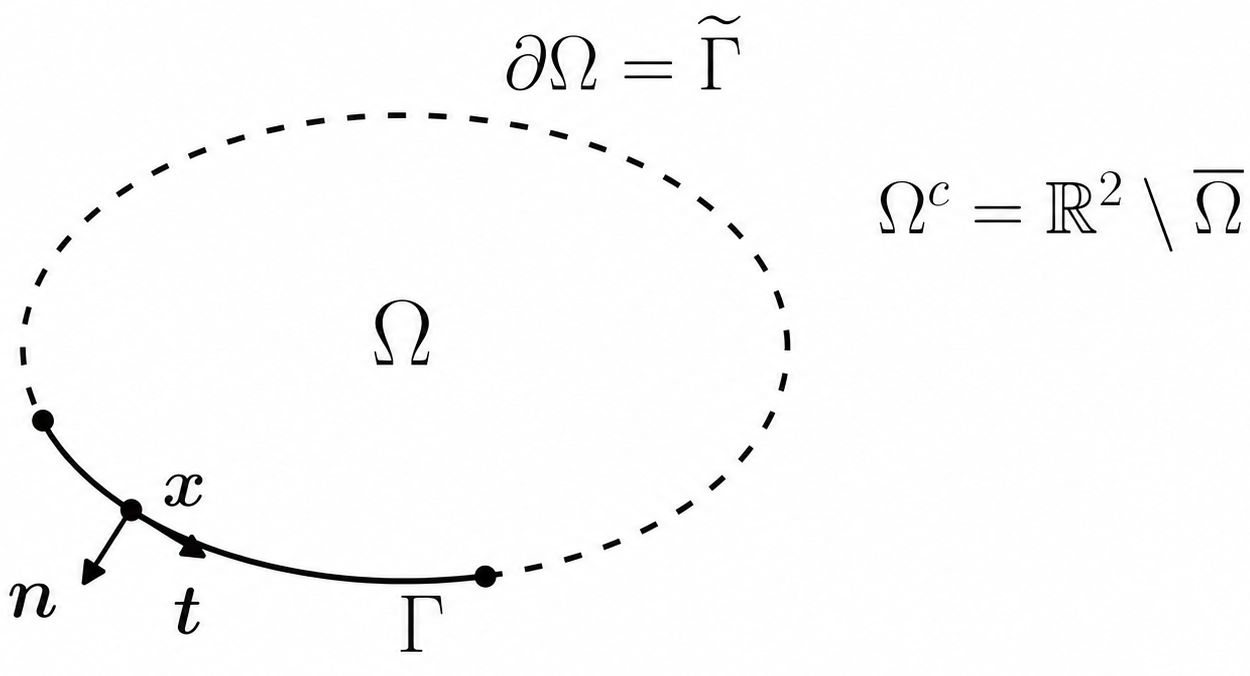}
  \caption{The open arc $\Gamma$ and the closed curve
  $\widetilde{\Gamma}=\partial \Omega$.}
  \label{curve0}
\end{figure}

To define a variational solution to (\ref{navier1})-(\ref{rad1}) in appropriate Sobolev spaces, we first introduce some notation. We extend $\Gamma$ to an arbitrary smooth simple closed curve $\widetilde{\Gamma}=\pa \Omega$ circumscribing a bounded domain $\Omega$ with boundary $\pa \Omega$ (see Figure~\ref{curve0}). Denote $\Omega^c=\mathbb{R}^2\setminus\overline{\Omega}$. 
For $s\in\mathbb{R}$, let $H^s(\widetilde{\Gamma})$ denote
the standard Sobolev space on the closed curve
$\widetilde{\Gamma}$~\cite{CDD03}.
The Sobolev spaces on the open arc $\Gamma$ are defined by
\be
\label{defsob}
H^s(\Gamma)=\{u:u=\hat{u}|_{\Gamma},\,\hat{u}\in H^s(\widetilde{\Gamma})\},\quad
\widetilde{H}^s(\Gamma)=\{u\in H^s(\widetilde{\Gamma}):\operatorname{supp}(u)\subset\overline{\Gamma}\}.
\en
They satisfy the dual pairing property (see \cite{JPY24}):
$\widetilde{H}^{-s}(\Gamma)=[H^s(\Gamma)]^*,\, \forall\, s\in\mathbb{R}$.
Let $B_R:=\{\bm x\in \mathbb{R}^2:|\bm x|<R \}$. We denote by $v\in H_{\mathrm{loc}}^2(\Omega_{\Gamma})$ if $v\in H^2(\Omega_{\Gamma}\cap B_R)$ for all $R>0$. In this case we have $v\in H^2(\Omega)$ and $v\in H^2(\Omega^c\cap B_R)$ for a sufficiently large $R$. Then by the trace theorem, the one-sided traces of $v$ on $\Gamma$ can be defined by
\ben
\gamma_j^+ v:=
\left.
\widetilde{\gamma}_j^+
\bigl(v|_{\Omega^c\cap B_R}\bigr)
\right|_\Gamma
\in H^{3/2-j}(\Gamma), \quad
\gamma_j^- v:=
\left.
\widetilde{\gamma}_j^-
\bigl(v|_{\Omega}\bigr)
\right|_\Gamma
\in H^{3/2-j}(\Gamma),
\quad j=0,1,
\enn
where $\widetilde{\gamma}_0^\pm$ and
$\widetilde{\gamma}_1^\pm$ denote the Dirichlet and normal derivative
traces on $\widetilde{\Gamma}$ taken from  $\Omega^c\cap B_R$ and $\Omega$, respectively. The trace operators $\gamma_j^{\pm},\,j=0,1$ are surjections from $H^2_{\mathrm{loc}}(\Omega_{\Gamma})$ to $H^{3/2-j}(\Gamma)$. When $\gamma_j^+v=\gamma_j^-v$, we denote the trace
by $\gamma_jv$. 

Now, similar to the Helmholtz scattering problem by an open arc \cite{WS90}, we define the variational solution of biharmonic scattering problem (\ref{navier1})-(\ref{rad1}) under the assumption $u_D\in H^{3/2}(\Gamma),\,u_N\in H^{1/2}(\Gamma)$. We call $u\in H^2_{\mathrm{loc}}(\Omega_{\Gamma})$ a variational solution if $u$ has the following three properties:
\begin{itemize}
    \item The variational formulation
    \be
    \label{variational}
    \int_{\Omega_{\Gamma}}(\Delta u\cdot \Delta \zeta-k^4 u\zeta)d \bm x=0,
    \en
    where the test function $\zeta \in H_{\mathrm{loc}}^2(\Omega_{\Gamma})$ has bounded support and satisfies $\gamma_0\zeta=\gamma_1\zeta=0$.
    \item The boundary conditions
    \be
    \gamma_0 u=u_D,\qquad \gamma_1 u=u_N.
    \en
    \item The radiation conditions (\ref{rad1}).
\end{itemize}

The following lemma allows us to require (\ref{rad1}) hold pointwise for the variational solution $u$:

\begin{lemma} \label{lem:continue}
If $u\in H^2_{\mathrm{loc}}(\Omega_\Gamma)$ satisfies the variational formulation (\ref{variational}), then $u$
is smooth in $\Omega_{\Gamma}$ (i.e. there exists a $C^{\infty}$-representative).
\end{lemma}

\begin{proof}
It follows from (\ref{variational}) that $\Delta^2u-k^4u=0$ in the
distributional sense in $\Omega_\Gamma$.
Since $\Delta^2-k^4$ is a constant-coefficient elliptic operator,
interior elliptic regularity
\cite[Chapter 8]{R91}
yields $u\in C^\infty(\Omega_\Gamma)$.
\end{proof}

To simplify the equation (\ref{navier1}), we define two auxiliary functions \cite{DL24}:
\be
\label{aux}
v_H=-\frac{1}{2 k^2} (\Delta u-k^2 u),\quad v_M=\frac{1}{2 k^2}(\Delta u+k^2 u).
\en
Lemma~\ref{lem:continue} ensures that $v_H,\,v_M$ are smooth over $\Omega_{\Gamma}$. From (\ref{navier1}) and (\ref{rad1}) we know $v_H$ and $v_M$ satisfy the Helmholtz and modified Helmholtz equations
\be
\label{navier2}
\Delta v_H +k^2 v_H=0,\quad \Delta v_M-k^2 v_M=0\quad \mbox{in}\quad \Omega_{\Gamma},
\en
and radiation conditions
\be
\label{rad2}
\lim_{r\to +\infty}r^{1/2}(\pa_{r}v_H -ikv_H)=0,\quad \lim_{r\to +\infty}r^{1/2}(\pa_r v_M-ik v_M)=0,\quad r=|\bm x|,
\en
respectively. 
It follows from the properties of the modified Helmholtz equation \cite{DL24} that $v_M$ and $\pa_r v_M$ decay exponentially at infinity.

We now present the uniqueness result for the variational solution:

\begin{theorem}
\label{thm:uniqueness}
The scattering problem (\ref{navier1})-(\ref{rad1}) has at most one variational solution.
\end{theorem}
\begin{proof}
Assume $u_D=u_N=0$. Let $B_R\supset \Omega$ for a sufficiently large $R$, and $\chi_R(\bm x)$ be a $C^{\infty}$-cut off function that equals 1 on $B_R$ and vanishes on $\mathbb{R}^2\setminus \overline{B_{2R}}$. Setting $\zeta=\chi_R \overline{u}$ in (\ref{variational}) yields
\be
\int_{ \Omega_{\Gamma}\cap B_R}  ( |\Delta u|^2-k^4|u|^2) d\bm x
=-\int_{B_{2R}\setminus\overline{B_R}}[\Delta u \cdot \Delta (\chi_R\overline{u})-k^4 \chi_R|u|^2] d\bm x.
\en
Applying Green’s second identity on $B_{2R}\setminus\overline{B_R}$ and noting that all boundary terms on $\pa B_{2R}$ vanish, we have 
\be\label{vanish}
\int_{ \Omega_{\Gamma}\cap B_R} (|\Delta u|^2-k^4|u|^2) d\bm x
=\int_{\pa B_R} ( \pa_{r}\overline{u} \Delta u  -\overline{u} \pa_r \Delta u) d s_{\bm x}.
\en
Then substituting $u=v_H+v_M$ and $\Delta u=-k^2(v_H-v_M)$ into the right-hand side of (\ref{vanish}) and taking the imaginary part on both sides gives
\be
\operatorname{Im}\,(\int_{\pa B_R}v_H\pa_{r}\overline{v_H}  d s_{\bm x})=\operatorname{Im}\,(\int_{\pa B_R}{v_M}\pa_{r} \overline{v_M} d s_{\bm x}).
\en
From radiation conditions (\ref{rad2})
\begin{align*}
&\lim_{R\to +\infty} \int_{\pa B_R}|\pa_{r} v_H-ik v_H|^2 d s_{\bm x} \\=&\lim_{R\to +\infty} \int_{\pa B_R} \{ |\pa_{r}v_H|^2+k^2|v_H|^2+2k\operatorname{Im}\,(v_H \pa_{r}\overline{v_H})\} d s_{\bm x} \\ 
=&\lim_{R\to +\infty} \int_{\pa B_R} \{ |\pa_{r}v_H|^2+k^2|v_H|^2+2k\operatorname{Im}\,(v_M \pa_{r}\overline{v_M})\} d s_{\bm x}=0.
\end{align*}
 Moreover, since $v_M$ and $\pa_r v_M$ decay exponentially when $R\to \infty$, we have $\lim_{R\to +\infty} \int_{\pa B_R} \operatorname{Im}\,(v_M \pa_{r}\overline{v_M}) d s_{\bm x}=0$, thus
\be
\lim_{R\to +\infty} \int_{\pa B_R} \{ |\pa_{r}v_H|^2+k^2| v_H|^2\} d s_{\bm x}=0.
\en
Using Rellich's lemma yields $v_H|_{\Omega^c}\equiv0$. By \cite[Theorem 2.3]{CK13} we know $v_H\equiv0$ on any compact set $K_{\Gamma}\subset \Omega_{\Gamma}$, hence $v_H \equiv0$.  From (\ref{aux}), $u$ is a solution of modified Helmholtz equation over $\Omega_{\Gamma}$ with $\gamma_0u=\gamma_1u=0$, then $u\equiv0$ can be directly derived by Green's representation formula \cite{N01}. This completes the proof.
\end{proof}

\subsection{Boundary integral equation}
\label{sec:2.2}
In this section, we derive a boundary integral equation equivalent to (\ref{navier1})-(\ref{rad1}). Define the fundamental solution of the biharmonic wave operator by:
\be
\label{funda}
G(\bm x,\bm y)=\frac{1}{2 k^2}[G_H(\bm x,\bm y)-G_M(\bm x,\bm y)],
\en
where
\ben
G_H(\bm x,\bm y)=\frac{i}{4}H_0^{(1)}(k|\bm x-\bm y|), \quad G_M(\bm x,\bm y)=\frac{i}{4}H_0^{(1)}(ik|\bm x-\bm y|),
\enn
are the fundamental solutions of the Helmholtz and modified Helmholtz equation, respectively. According to \cite{NAH25}, $G(\bm x,\bm y)$ admits the following expansion as $|\bm x-\bm y|\to 0$
\begin{equation}
\label{expansion}
\begin{aligned}
G(\bm x,\bm y)
&= G_0(\bm x,\bm y)+G_{\infty}(\bm x,\bm y) \\
&\quad +\frac{1}{4\pi k^2}
\sum_{m=3}^{\infty}
\frac{1-(-1)^m}{2^{2m}(m!)^2}
(k|\bm x-\bm y|)^{2m}
\log|\bm x-\bm y|,
\end{aligned}
\end{equation}
where
$G_0(\bm x,\bm y)=\frac{1}{8\pi}|\bm x-\bm y|^2 \log|\bm x-\bm y|$
is the fundamental solution of the static biharmonic equation , and $G_{\infty}(\bm x,\bm y)$ is a $C^{\infty}$-function of $\bm x$ and $\bm y$. For notational convenience, we place the tangent or normal vector in the subscript of the kernel, meaning differentiation with respect to the corresponding direction. For example, $G_{\bm t_{\bm x}}(\bm x,\bm y):=\lim_{\bm z\to\bm x}\bm t_{\bm x}\cdot \nabla_{\bm z}G(\bm z,\bm y)$, $G_{\bm t_{\bm y}\bm n_{\bm x}}(\bm x,\bm y)=\lim_{\bm z\to \bm x,\bm w\to\bm y}\bm t_{\bm y}\cdot\nabla_{\bm w}[\bm n_{\bm x}\cdot \nabla_{\bm z}G(\bm z,\bm w)]$.

For $F\in H^2_{\mathrm{loc}}(\Omega_{\Gamma})$, we define the jumps
of $F$ and its normal derivative across $\Gamma$ by
$[\![F]\!]=\gamma_0^+F-\gamma_0^-F,\,
[\![\pa_{\bm n}F]\!]=\gamma_1^+F-\gamma_1^-F$.
If $F$ is sufficiently smooth up to both faces of $\Gamma$,
these definitions agree with the classical pointwise jumps.
Analogously to the Helmholtz case, we have the following Green representation formula for the biharmonic problem:
\begin{theorem}
Assume that $\Gamma=\pa \Omega$ is a closed curve.
Let $u\in C^4(\Omega_{\Gamma}) \cap C^3(\overline{\Omega})
\cap C^3(\overline{\Omega^c})$ satisfy~(\ref{navier1})
in both $\Omega$ and $\Omega^c$ and the radiation
conditions~(\ref{rad1}) at infinity.
Then the following Green's representation formula holds:
\be
\label{green0}
\begin{aligned}
u(\bm x)=&\int_{\Gamma} \{ G(\bm x,\bm y) [\![ \pa_{\bm n}\Delta u(\bm y)]\!]- G_{\bm n_{\bm y}}(\bm x,\bm y)[\![ \Delta u(\bm y)]\!]\} d s_{\bm y} \\
+ &\int_{\Gamma} \{ \Delta_{\bm y} G(\bm x,\bm y) [\![\pa_{\bm n} u(\bm y)]\!] -  \pa_{{\bm n}_{\bm y}}\Delta_{\bm y}G(\bm x,\bm y)  [\![u(\bm y)]\!]  \} d s_{\bm y} ,\quad \bm x \in \Omega_{\Gamma}.
\end{aligned}
\en
\end{theorem}

\begin{proof}
By (\ref{aux}) we have $v_H,v_M\in C^2(\Omega_{\Gamma})\cap C^1(\overline{\Omega})\cap C^1(\overline{\Omega^c})$. Combining the interior and exterior Green representation
formulas for the Helmholtz and modified Helmholtz equations,
and using (\ref{rad2}), we obtain \cite{N01}:
\begin{align}
v_H(\bm x)&=\int_{\Gamma}\{ \pa_{\bm n_{\bm y}}G_H(\bm x,\bm y)[\![v_H(\bm y)]\!]-G_H(\bm x,\bm y)[\![\pa_{\bm n}v_H(\bm y)]\!] \} d s_{\bm y},\quad \bm x\in \Omega_{\Gamma}. \\
v_M(\bm x)&=\int_{\Gamma}\{ \pa_{\bm n_{\bm y}}G_M(\bm x,\bm y)[\![v_M(\bm y)]\!]-G_M(\bm x,\bm y)[\![\pa_{\bm n}v_M(\bm y)]\!] \} d s_{\bm y},\quad \bm x\in \Omega_{\Gamma}.
\end{align}
Adding the two representations and utilizing the identities
$u=v_H+v_M$, $2k^2 G=G_H-G_M$, and $-2\Delta_{\bm y}G=G_H+G_M$,  
we derive (\ref{green0}).
\end{proof}

Now assume $\Gamma\subset\widetilde{\Gamma}$ is an open arc. Inspired by Green's formula, we introduce the biharmonic single- and double-layer potentials
\begin{align*} \label{potentials}
\bm V[\phi_1](\bm x)=\int_{\Gamma} G (\bm x,\bm y)\phi_1(\bm y)d s_{\bm y},\quad \bm D[\phi_2] (\bm x)=\int_{\Gamma}  G_{\bm n_{\bm y}}(\bm x,\bm y) \phi_2(\bm y) d s_{\bm y},\,\,\, \bm x\in \Omega_{\Gamma},
\end{align*}
and boundary integral operators (BIOs)
\begin{align*}
&\bm S[\phi_1](\bm x)=\int_{\Gamma} G (\bm x,\bm y)\phi_1(\bm y)d s_{\bm y},\quad \bm K[\phi_2] (\bm x)=\int_{\Gamma}  G_{\bm n_{\bm y}}(\bm x,\bm y) \phi_2(\bm y) d s_{\bm y},\\
&\bm K^*[\phi_1](\bm x)=\int_{\Gamma} G_{\bm n_{\bm x}} (\bm x,\bm y)\phi_1(\bm y)d s_{\bm y},\quad \bm N[\phi_2] (\bm x)=\int_{\Gamma}  G_{\bm n_{\bm x}\bm n_{\bm y}}(\bm x,\bm y) \phi_2(\bm y) d s_{\bm y},\,\,\, \bm x \in \Gamma.
\end{align*}
 The jump relations for the Helmholtz/modified Helmholtz
layer potentials~\cite{N01} yield
\be\label{jumprelation}
\begin{aligned}
    \gamma_0^{\pm}\bm V[\phi_1]&=\bm S[\phi_1],\quad \gamma_0^{\pm}\bm D[\phi_2]=\bm K[\phi_2], \\
    \gamma_1^{\pm}\bm V[\phi_1]&=\bm K^*[\phi_1],\quad \gamma_1^{\pm}\bm D[\phi_2]=\bm N[\phi_2].
\end{aligned}
\en
The boundary conditions imply $[\![u]\!]=[\![\partial_{\bm n}u]\!]=0$.
Formally applying (\ref{green0}) therefore leads to the
following boundary integral equation
\be
\label{bie1}
\bm A \bm \phi = \bm F\quad \mbox{on}\quad \Gamma,\quad
\bm A=
\begin{pmatrix}
\bm S & \bm K \\ \bm K^* & \bm N
\end{pmatrix},\quad
\bm F=\begin{pmatrix}
u_D \\ u_N
\end{pmatrix},
\en
where $\bm\phi=(\phi_1,\,\phi_2)^{\top}
=([\![\pa_{\bm n}\Delta u]\!],\,-[\![\Delta u]\!])^{\top}$.
In terms of these densities, the scattered field $u$ admits
the representation
\be
\label{represent}
u(\bm x)=\bm V[\phi_1](\bm x)+\bm D[\phi_2](\bm x),
\quad \bm x\in\Omega_{\Gamma}.
\en
The equivalence between the BIE~(\ref{bie1}) and the
variational problem will be justified in Section~\ref{sec:3.1}.

\section{Well-posedness and edge singularities}
\label{sec:3}

In order to proceed with the study of BIE (\ref{bie1}), we introduce the concept of pseudodifferential operators ($\Psi$DOs). Let $\mathcal{S}(\mathbb{R}^n)$ and $\mathcal{S}^{\prime}(\mathbb{R}^n)$ denote the Schwartz function space and its dual, $n\in \mathbb{N}_+$. The Fourier and inverse Fourier transform on $\mathcal{S}^{\prime}(\mathbb{R}^n)$ are defined as follows:
\ben
\mathscr{F}_{\bm x \to \bm \xi} \phi (\bm \xi)= \int_{\mathbb{R}^n} e^{i \bm \xi \cdot \bm x}  \phi(\bm x) d \bm x,\quad \mathscr{F}^{-1}_{\bm \xi \to \bm x} \psi (\bm x)=(2\pi)^{-n}\int_{\mathbb{R}^n}e^{-i\bm \xi \cdot \bm x} \psi(\bm \xi)d \bm \xi,
\enn
for all $\phi,\,\psi \in \mathcal{S}^{\prime}(\mathbb{R}^n)$. We sometimes denote $\mathscr{F}_{\bm x\to \bm \xi}\phi(\bm \xi)$ by $\widetilde{\phi}(\bm \xi)$. 

Let $\Omega\subset\mathbb{R}^n$ be an open set and
$m\in\mathbb{R}$. The symbol class
$\mathcal{S}^m(\Omega\times\mathbb{R}^n)$ of order $m$
consists of all functions
$a\in C^{\infty}(\Omega\times\mathbb{R}^n)$ satisfying
\ben
|\pa_{\bm x}^{\beta}\pa_{\bm \xi}^{\alpha}
a(\bm x,\bm \xi)|
\leq C_{K,\alpha,\beta}\langle\bm \xi\rangle^{m-|\alpha|},
\quad
\langle\bm \xi\rangle=(1+|\bm \xi|^2)^{1/2},
\enn
for all $\bm x\in K$ and $\bm \xi\in\mathbb{R}^n$,
where $K\subset\Omega$ is an arbitrary compact set,
$\alpha,\beta\in\mathbb{N}_0^n$ are arbitrary multi-indices,
and $C_{K,\alpha,\beta}$ is a positive constant.
The pseudodifferential operator $a(\bm x,D)$ associated
with the symbol $a\in \mathcal{S}^m(\Omega\times\mathbb{R}^n)$ is defined by
\ben
a(\bm x,D)\phi(\bm x)
=\mathscr{F}^{-1}_{\bm \xi\to\bm x}
[a(\bm x,\bm \xi)\widetilde{\phi}(\bm \xi)],
\quad \phi\in C_0^{\infty}(\Omega).
\enn
We denote
the class of all such operators by
$\mathrm{OPS}^m(\Omega\times\mathbb{R}^n)$.
 
 A symbol $a(\bm x,\bm \xi)\in \mathcal{S}^m(\Omega\times\mathbb{R}^n)$ is called a classical symbol if there exist functions $a_j(\bm x,\bm \xi)$ with  
\ben
a_j\in\mathcal{S}^{m-j}(\Omega\times\mathbb{R}^n),\quad a_{j}(\bm x,t\bm\xi)=t^{m-j}a_j(\bm x,\bm \xi),\quad \forall\,j\in\mathbb{N}_0,\,\,t>0,\,\,|\bm \xi|\geq 1,
\enn
and $a-\sum_{j=0}^k a_j \in \mathcal{S}^{m-k-1}(\Omega\times\mathbb{R}^n)$ for all $k\in\mathbb{N}_0$.
In this case we write $a\sim \sum_{j=0}^{\infty}a_j$, and $\sigma_0(a(\bm x,D)):=a_0(\bm x,\bm \xi)$ is called the principal symbol of $a(\bm x,D)$. 

Pseudodifferential operators on a manifold $\mathcal{M}\subset \mathbb{R}^{n+1}$ with codimension 1 are defined in the standard way, involving some fixed finite covering $\{ U_j\}_{j=1}^N$ of $\mathcal{M}$, appropriate diffeomorphisms $\chi_j:U_j\to V_j\subset \mathbb{R}^n$, and a partition of unity subordinate to the fixed covering. The localized operators, expressed in these coordinates, are
required to belong to the corresponding pseudodifferential operator class defined above. 

A well-known property of pseudodifferential operators is about the continuity between Sobolev spaces. Let $\widetilde{\Gamma}\subset \mathbb{R}^2$ be a closed curve, which can be seen as a one-dimensional manifold. If $\widetilde{V}\in \mathrm{OPS}^m(\widetilde{\Gamma}\times\mathbb{R})$, then $\widetilde{V}:H^s(\widetilde{\Gamma})\to H^{s-m}(\widetilde{\Gamma})$ is continuous \cite[Chapter 8]{G08}. 
Moreover, let $\Gamma\subset\widetilde{\Gamma}$ be an open arc, $p_{\Gamma}$ denote the restriction operator from $\widetilde{\Gamma}$ to $\Gamma$ and $e_{\Gamma}$ denote the zero extension operator from $\Gamma$ to $\widetilde{\Gamma}$. Then $V:=p_{\Gamma}\widetilde{V}e_{\Gamma}$ is continuous from $\widetilde{H}^s(\Gamma)$ to $H^{s-m}(\Gamma)$. For more details about pseudodifferential operators we refer to \cite{CD01,E81,T81}.

\subsection{Well-posedness analysis}
\label{sec:3.1}

Without loss of generality, we use an arc-length parameterization $\bm x(t)=(x_1(t),x_2(t))^{\top}, \,|\bm x^{\prime}(t)|=1,\,t\in [0,\,L]$ of $\widetilde{\Gamma}$, where $L$ denotes the length of $\widetilde{\Gamma}$. Analogously, $\bm y$ is parameterized by $\bm y=\bm x(\tau),\,\tau\in[0,\,L]$. Let $\widetilde{\bm A}$ be an integral operator defined on $\widetilde{\Gamma}$ with the same form of $\bm A$ in (\ref{bie1}), the corresponding components are denoted by $\widetilde{\bm S},\,\widetilde{\bm K},\,\widetilde{\bm K}^{*}$ and $\widetilde{\bm N}$. The following lemma evaluates the symbol of $\widetilde{\bm A}$ as a pseudodifferential operator:

\begin{lemma}
\label{lem:symbol}
Let $\widetilde{\Gamma}=\pa \Omega$ be a closed curve. The boundary integral operator $\widetilde{\bm A}$ is a classical pseudodifferential operator of order $\begin{pmatrix}
    -3 & -3\\ -3 &-1
\end{pmatrix}$ with the principal symbol
\be
\label{principal}
\sigma_0 (\widetilde{\bm A})(t,\xi)=\frac{1}{4}\begin{pmatrix} |\xi|^{-3} & -\kappa_{\Gamma}(t)  |\xi|^{-3} \\ -\kappa_{\Gamma}(t)  |\xi|^{-3} & |\xi|^{-1}
\end{pmatrix},\qquad \xi\neq 0,
\en
where $\kappa_{\Gamma}(t)$ denotes the curvature at $\bm x(t)$.
 More precisely, the full symbol of $\widetilde{\bm A}$ admits an asymptotic expansion of the form $\bm a(t,\xi )\sim\sum_{j=0}^{\infty}\bm a_j(t,\xi)$, where $\bm a_j$ has homogeneous entries of degrees $\begin{pmatrix}
    -3-j & -3-j \\ -3-j &-1-j
\end{pmatrix}$ and satisfies the transmission conditions
\be
\label{condition}
 \bm a_j (t,-1) =(-1)^{j}  \bm a_j (t,1),\quad t\in[0,\, L],\quad \forall\, j\in\mathbb{N}_0.
\en
\end{lemma}

\begin{proof}

The kernel expansion (\ref{expansion}) and
\cite[Section~11.4.4]{HW21} show that
$\widetilde{\bm A}$ is a classical pseudodifferential operator
with principal symbol (\ref{principal}). A direct calculation shows that the kernel of the components of $\widetilde{\bm A}$ can be expanded as a series of $(t-\tau)^j\log |t-\tau|$, $j\geq2$ for $\widetilde{\bm S},\,\widetilde{\bm K},\,\widetilde{\bm K}^{*}$ and $j\geq 0$ for $\widetilde{\bm N}$. It then follows from \cite[Theorem 11.2.2]{HW21} that
\be \label{aj} \bm a_j(t,\xi)=\begin{pmatrix}
c_{1,j}(t)|\xi|^{-3} & c_{2,j}(t)|\xi|^{-3} \\ c_{3,j}(t) |\xi|^{-3}  & c_{4,j}(t)|\xi|^{-1}
\end{pmatrix}\xi^{-j},\,\,c_{i,j}\in C^{\infty}([0,\,L]),\,\,1\leq i \leq 4.
\en
Thus, (\ref{condition}) holds automatically.
\end{proof}                

\begin{remark}
  Indeed, since $\widetilde{\bm A}$ is a negative-order pseudodifferential operator, (\ref{principal}) and (\ref{aj}) of Lemma~\ref{lem:symbol} merely provide an expression for the symbol of $\widetilde{\bm A}$ outside a neighborhood of $\xi=0$, not a continuous function on $[0,\,L]\times\mathbb{R}$. The standard symbol of $\widetilde{\bm A}$ should also be multiplied by a $C^{\infty}$ cut-off function $\chi$ with $\chi(\xi)=0$ for $|\xi|\leq1/2$ and $\chi(\xi)=1$ for $|\xi|>1$. In this section, as well as in the analysis of the half-line model pseudodifferential equations in Section~\ref{sec:3.2}, we omit this cut-off function. \cite[Lemma B.6.1]{CDD03} ensures that such an omission is justified.
\end{remark}

Define the truncated pseudodifferential operator
$\bm A=p_\Gamma\widetilde{\bm A}e_\Gamma$ on $\Gamma$. Lemma~\ref{lem:symbol} implies that $\bm A$ is continuous from $\widetilde{H}^{-3/2}(\Gamma)\times \widetilde{H}^{-1/2}(\Gamma)$ to $H^{3/2}(\Gamma)\times H^{1/2}(\Gamma)$. Now we generalize the BIE (\ref{bie1}) to the case where $u$ is a variational solution of (\ref{navier1})-(\ref{rad1}). In this situation, we need to first define $[\![\Delta u]\!]\in\widetilde{H}^{-1/2}(\Gamma)$ and $[\![\pa_{\bm n}\Delta u]\!]\in\widetilde{H}^{-3/2}(\Gamma)$ on $\Gamma$ by means of the duality pairing. 

\begin{lemma}
\label{lem:minus}
Let $u\in H^2_{\mathrm{loc}}(\Omega_{\Gamma})$ be a variational solution of (\ref{navier1})-(\ref{rad1}). Then there exists a unique pair of distributions $\lambda \in \widetilde{H}^{-1/2}(\Gamma)$, $\mu\in \widetilde{H}^{-3/2}(\Gamma)$, satisfying
\be
\label{greens}
\int_{\Omega_{\Gamma}}(\Delta u \Delta v-k^4 uv)d \bm x=
-\langle \lambda,\gamma_1 v\rangle_{\widetilde{H}^{-1/2}(\Gamma),H^{1/2}(\Gamma)}
+\langle\mu,\gamma_0 v \rangle_{\widetilde{H}^{-3/2}(\Gamma),H^{3/2}(\Gamma)},
\en
for every compactly supported $v\in H^2(\mathbb R^2)$. 
\end{lemma}

\begin{proof}
For every admissible test function $v$, the trace theorem gives
$\gamma_0v\in H^{3/2}(\Gamma)$ and
$\gamma_1v\in H^{1/2}(\Gamma)$. If $\gamma_0v=\gamma_1v=0$, then (\ref{variational}) implies
that the left-hand side of (\ref{greens}) vanishes. Thus, the left-hand side of (\ref{greens}) depends only on
$(\gamma_0v,\gamma_1v)$. By applying a continuous right inverse of the joint trace map \cite{G08}, 
we obtain a lifting $Ev\in H^2(\mathbb R^2)$ supported in a fixed sufficiently
large ball $B_R$, with $\gamma_jEv=\gamma_jv$ for $j=0,1$, and
\ben
\| E v\|_{H^2(\mathbb{R}^2)} \leq C_{\Omega}(\| \gamma_0v\|_{H^{3/2}(\Gamma)}+\|\gamma_1 v\|_{H^{1/2}(\Gamma)}),
\enn
which yields
\begin{align*}
|\int_{\Omega_{\Gamma}}(\Delta u \Delta v-k^4 uv)d \bm x| 
\leq C_{k,\Omega} \|u\|_{H^2(\Omega_{\Gamma}\cap B_R)}(\| \gamma_0v\|_{H^{3/2}(\Gamma)}+\|\gamma_1 v\|_{H^{1/2}(\Gamma)}),
\end{align*}
where the constants $C_{\Omega}$ and $C_{k,\Omega}$ are independent of $v$.
Since arbitrary pairs in
$H^{3/2}(\Gamma)\times H^{1/2}(\Gamma)$ admit such liftings,
Sobolev duality yields a unique pair
$\lambda\in\widetilde H^{-1/2}(\Gamma)$ and
$\mu\in\widetilde H^{-3/2}(\Gamma)$ satisfying (\ref{greens}). 
\end{proof}

Throughout the remainder of this paper, 
we keep the notation $[\![\Delta u]\!]$ and $[\![\pa_{\bm n}\Delta u]\!]$ for the distributions $\lambda\in \widetilde{H}^{-1/2}(\Gamma)$ and $\mu\in \widetilde{H}^{-3/2}(\Gamma)$ introduced in Lemma~\ref{lem:minus}, and Sobolev duality pairings on $\Gamma$ are still written in integral form. 

From (\ref{expansion}) we have $G(\bm x,\,\cdot)\in H^2_{\mathrm{loc}}(\mathbb{R}^2)$ for fixed $\bm x\in\Omega_{\Gamma}$. Taking $v=\chi_R(\bm y)G(\bm x,\bm y)$ in (\ref{greens}), where $\chi_R$ is a smooth cut-off function equal to $1$ on $B_R$, and $0$ outside ${B_{2R}}$ for a sufficiently large $R$ satisfying $\bm x\in B_R,\,\Gamma\subset B_R$, we obtain
\be
\label{bies1}
\begin{aligned}
&\bm V[\,[\![\pa_{\bm n}\Delta u]\!]\,]-\bm D[\,[\![\Delta u]\!]\,] \\=&
\int_{\Omega_{\Gamma}} \{\Delta_{\bm y}[\chi_R (\bm y)G(\bm x,\bm y)]\Delta u(\bm y)  -k^4 \chi_R (\bm y)G(\bm x,\bm y)u(\bm y)\}d \bm y.
\end{aligned}
\en
Let $B_{\epsilon}(\bm x)=\{\bm z:|\bm z -\bm x|<\epsilon\}\subset B_R\cap \Omega_{\Gamma}$, $\epsilon>0$. 
Applying Green's second identity on both
$B_R\setminus \overline{B_{\epsilon}(\bm x)}$ and
$B_{2R}\setminus\overline{B_R}$, the right-hand side
of (\ref{bies1}) can be written in the form
$\lim_{\epsilon\to 0}I_{\epsilon}(\bm x) +I_R(\bm x)$, with
\begin{align*}
I_{\epsilon}(\bm x)
&:=\int_{\partial B_{\epsilon}(\bm x)}
\bigl\{
\pa_{\bm n_{\bm y}}\Delta_{\bm y}G(\bm x,\bm y)u(\bm y)
-\Delta_{\bm y}G(\bm x,\bm y)
\pa_{\bm n_{\bm y}}u(\bm y)
\bigr\}\,d s_{\bm y},\\
I_R(\bm x)
&:=\int_{\pa B_R}
\Bigl\{
G(\bm x,\bm y)\pa_r\Delta u(\bm y)
-\pa_{r_{\bm y}}G(\bm x,\bm y)\Delta u(\bm y)\\
&\qquad\quad
+\Delta_{\bm y}G(\bm x,\bm y)\pa_r u(\bm y)
-\pa_{r_{\bm y}}\Delta_{\bm y}G(\bm x,\bm y)u(\bm y)
\Bigr\}\,d s_{\bm y}.
\end{align*}
A direct calculation gives
\begin{align*}
\lim_{\epsilon\to 0}I_{\epsilon}(\bm x)
&=\lim_{\epsilon\to 0}\int_{\partial B_{\epsilon}(\bm x)}
\left\{\frac{1}{2\pi\epsilon}u(\bm y)
-\frac{1}{2\pi}(1+\log\epsilon)
\partial_{\bm n_{\bm y}}u(\bm y)\right\}
d s_{\bm y}=u(\bm x),\\
I_R(\bm x)
&=\int_{\partial B_R}\bigl\{
(\partial_{r_{\bm y}}-ik)G_H(\bm x,\bm y)\,v_H(\bm y)
-G_H(\bm x,\bm y)(\partial_r-ik)v_H(\bm y)
\bigr\}\,d s_{\bm y}\\
&\quad+\int_{\partial B_R}\bigl\{
\partial_{r_{\bm y}}G_M(\bm x,\bm y)\,v_M(\bm y)
-G_M(\bm x,\bm y)\partial_r v_M(\bm y)
\bigr\}\,d s_{\bm y}.
\end{align*}
As $R\to \infty$, $v_M$ and $\pa_r v_M$ decay exponentially. In addition, it follows from \cite{CK13} that
\ben
G_H=O(R^{-1/2}),\quad
v_H=O(R^{-1/2}),\quad
(\partial_{r_{\bm y}}-ik)G_H=o(R^{-1/2}).
\enn
Together with radiation conditions (\ref {rad2}), we have $I_R(\bm x)=0$, which gives
\be
\label{bies2}
u(\bm x)=\bm V[\,[\![\pa_{\bm n}\Delta u]\!]\,]-\bm D[\,[\![\Delta u]\!]\,],\quad \bm x\in\Omega_{\Gamma}.
\en

Note that, the kernel expansion (\ref{expansion}) and the mapping properties of potential operators \cite[Lemma 8.1]{E81}, imply that the operators $\bm V$ and $\bm D$ are continuous from $\widetilde{H}^{-3/2}(\Gamma)$ and $\widetilde{H}^{-1/2}(\Gamma)$, respectively, to $H^2_{\mathrm{loc}}(\Omega_{\Gamma})$. Hence, the two terms on the right-hand side of (\ref{bies2}) both belong to $H^2_{\mathrm{loc}}(\Omega_{\Gamma})$. Since $C_0^{\infty}(\Gamma)$ is dense in $\widetilde{H}^s(\Gamma),\,s\in\mathbb{R}$, using the continuity of the potentials and trace operators,
together with Lemma~\ref{lem:symbol}, the jump relations (\ref{jumprelation}) still hold for $\phi_1=[\![\pa_{\bm n}\Delta u]\!]$, $\phi_2=-[\![\Delta u]\!]$. Therefore, BIE (\ref{bie1}) still holds for $[\![\Delta u]\!]\in \widetilde{H}^{-1/2}(\Gamma),\,[\![\pa_{\bm n}\Delta u]\!]\in \widetilde{H}^{-3/2}(\Gamma)$. 

On the other hand, if $\phi_1\in \widetilde{H}^{-3/2}({\Gamma}),\, \phi_2\in\widetilde{H}^{-1/2}({\Gamma})$ satisfy BIE (\ref{bie1}), then $ 
u(\bm x)=\bm V[\phi_1]+\bm D[\phi_2]\in H^2_{\mathrm{loc}}(\Omega_{\Gamma})$. Similarly, by the density of $C_0^{\infty}(\Gamma)$ in $\widetilde{H}^s(\Gamma)$ and the continuity of the potential operators, we obtain the variational identity
\be \label{variational2}
\int_{\Omega_{\Gamma}}(\Delta u \Delta \zeta-k^4 u\zeta)d \bm x=\langle\phi_1,\gamma_0 \zeta \rangle_{\widetilde{H}^{-3/2}(\Gamma),H^{3/2}(\Gamma)}+
\langle \phi_2,\gamma_1 \zeta\rangle_{\widetilde{H}^{-1/2}(\Gamma),H^{1/2}(\Gamma)},
\en
for every compactly supported $\zeta\in H^2(\mathbb R^2)$. Hence, $u$ satisfies the variational formulation (\ref{variational}).
Moreover, since the fundamental solution $G(\bm x,\bm y)$ satisfies the radiation conditions (\ref{rad1}) for $|\bm x|\to \infty$, fixed $\bm y\in\Gamma$, we know also satisfies (\ref{rad1}).

We summarize the above results in the following theorem:
\begin{theorem}
\label{thm:equiv}
 Let $u_D\in H^{3/2}(\Gamma),\,u_N\in H^{1/2}(\Gamma)$ be given data. If $u\in H^2_{\mathrm{loc}}(\Omega_{\Gamma})$ is a variational solution of the biharmonic scattering problem (\ref{navier1})-(\ref{rad1}), then $[\![\Delta u]\!]\in \widetilde{H}^{-1/2}(\Gamma),\, [\![\pa_{\bm n}\Delta u]\!]\in\widetilde{H}^{-3/2}(\Gamma)$ defined in Lemma~\ref{lem:minus} satisfy BIE (\ref{bie1}). If $\phi_1\in \widetilde{H}^{-3/2}({\Gamma}),\, \phi_2\in\widetilde{H}^{-1/2}({\Gamma})$ satisfy BIE (\ref{bie1}), then $u(\bm x)=\bm V[\,[\![\pa_{\bm n}\Delta u]\!]\,]-\bm D[\,[\![\Delta u]\!]\,]$ is the variational solution of (\ref{navier1})-(\ref{rad1}).
\end{theorem}

Finally, we establish the unique solvability of the biharmonic scattering problem: 
\begin{theorem}
For every $u_D\in H^{3/2}(\Gamma)$ and
$u_N\in H^{1/2}(\Gamma)$, the biharmonic scattering problem
(\ref{navier1})--(\ref{rad1}) has a unique variational solution.
\end{theorem}

\begin{proof}
By Theorem~\ref{thm:equiv}, it is enough to prove that the boundary
integral equation \eqref{bie1} is uniquely solvable. Set
 $X:=\widetilde H^{-3/2}(\Gamma)\times
    \widetilde H^{-1/2}(\Gamma)$ and 
 $Y:=H^{3/2}(\Gamma)\times H^{1/2}(\Gamma)$. By Lemma~\ref{lem:symbol} and \cite[Theorem~9.1.4]{HW21}, there is a compact operator $\bm C_0\colon X\to Y$ such that
\[
 \operatorname{Re}\langle(\bm A+\bm C_0)\bm\phi,\bm\phi\rangle_{Y,X}
 \ge C_1\|\phi_1\|^2_{\widetilde H^{-3/2}(\Gamma)}
    +C_2\|\phi_2\|^2_{\widetilde H^{-1/2}(\Gamma)}
 \ge c\|\bm\phi\|_X^2,
\]
with $c=\min\{C_1,C_2\}>0$. Hence the bounded sesquilinear form
 $b(\bm\phi,\bm\psi)
 :=\langle(\bm A+\bm C_0)\bm\phi,\bm\psi\rangle_{Y,X}$
is coercive, and the Lax--Milgram theorem
 shows that
$\bm A+\bm C_0\colon X\to Y$ is an isomorphism. Since $\bm A$
is a compact perturbation of an isomorphism,
$\bm A$ is a Fredholm operator with index 0. If $\bm A\bm\phi=0$, the associated potential
$u=\bm V[\phi_1]+\bm D[\phi_2]$ is a radiating solution of the
homogeneous variational problem and hence vanishes by
Theorem~\ref{thm:uniqueness}.
The identity (\ref{variational2}) then gives $\bm\phi=0$. Therefore $\bm A$ is bijective. This completes the proof.
\end{proof}

\subsection{Edge singularities of density function and solution}
\label{sec:3.2}
It is known that the solutions
to the problem of wave scattering by open surfaces may exhibit singular
behavior near the edge of the open surface (the two endpoints of a
two-dimensional open arc), even for smooth boundary data
\cite{BL12,BXY21,WS90}.
In this section, we study the singular behavior of the density
function $\bm\phi$ in (\ref{bie1}) at the endpoints of $\Gamma$.

By localization with smooth cut-offs and smooth local coordinate
changes, the endpoint singularity analysis of (\ref{bie1})
reduces to the half-line model \cite[Section~B.7]{CDD03}
\be
\label{psdeoriginal}
\bm p_+\widetilde{\bm A}\bm\phi=\bm g
\quad\mbox{on }\mathbb R_+,
\quad
\operatorname{supp}\bm\phi\subset\overline{\mathbb R_+}.
\en
Here $\bm p_+$ denotes restriction to $\mathbb R_+$,
and $\bm g$ is smooth near $x=0$ for smooth boundary data.
The same notation is retained for the localized density,
operator, and symbol.

The coordinate-change and composition formulas
\cite[Theorems~7.1.14, ~7.1.16]{HW21}
preserve classicality, the entrywise orders, and the parity
condition (\ref{condition}) of the BIE (\ref{bie1}) on $\Gamma$. We can choose a suitable extension away from $x=0$ to
retain these properties.
In particular, the principal symbol has the form
\ben
\sigma_0(\widetilde{\bm A})(x,\xi)
=
\begin{pmatrix}
c_1(x)|\xi|^{-3} & c_2(x)|\xi|^{-3}\\
c_3(x)|\xi|^{-3} & c_4(x)|\xi|^{-1}
\end{pmatrix},
\qquad \xi\ne0,
\enn
where $c_i-c_i(0)\in C_0^\infty(\mathbb R)$ and $c_1(0),c_4(0)>0$.
Moreover, in the expansion
$\bm a(x,\xi)\sim\sum_{j=0}^{\infty}\bm a_j(x,\xi)$,
the homogeneous components have entrywise degrees
$\begin{pmatrix}
-3-j&-3-j\\-3-j&-1-j
\end{pmatrix}$ and satisfy
\be
\label{pair-condition}
\bm a_j(x,-1)
=(-1)^j\bm a_j(x,1),
\qquad x\in\mathbb R,\quad j\in\mathbb N_0.
\en

In order to carry out the analysis of singular character, we introduce anisotropic Sobolev spaces with weight on $\mathbb{R}$ \cite{CD01}: 
$H^s_{\kappa}(\mathbb{R})=\{ u\,|\, x^k u\in H^{s+k}(\mathbb{R}),\,k=0,1,\ldots,\kappa\}$, for $s\in\mathbb{R},\kappa\in\mathbb{N}_0$.
As in~(\ref{defsob}), we define the Sobolev spaces on
the half-lines $\mathbb{R}_{\pm}$ by
\ben
H^s_{\kappa}(\mathbb{R}_{\pm})
=\{u:u=\widetilde{u}|_{\mathbb{R}_{\pm}},\,
\widetilde{u}\in H^s_{\kappa}(\mathbb{R})\},\quad
\widetilde{H}^s_{\kappa}(\mathbb{R}_{\pm})
=\{u\in H^s_{\kappa}(\mathbb{R}):
\operatorname{supp}(u)\subset\overline{\mathbb{R}_{\pm}}\}.
\enn
The corresponding Fr\'echet spaces are given by
\begin{align*}
H^s_{\infty}(\mathbb{R})
=\bigcap_{\kappa=0}^{\infty}H^s_{\kappa}(\mathbb{R}),\quad
H^s_{\infty}(\mathbb{R}_{\pm})
=\bigcap_{\kappa=0}^{\infty}H^s_{\kappa}(\mathbb{R}_{\pm}),\quad
\widetilde{H}^s_{\infty}(\mathbb{R}_{\pm})
=\bigcap_{\kappa=0}^{\infty}\widetilde{H}^s_{\kappa}(\mathbb{R}_{\pm}).
\end{align*}
For two-component vector-valued functions, we adopt the notation
\be
\label{comb}
\begin{aligned}
\mathbb{H}_{\kappa}^{(s_1,s_2)}(X)^2&={H}_{\kappa}^{s_1}(X)\times {H}_{\kappa}^{s_2}(X), \quad X=\mathbb{R},\mathbb{R}_{\pm},\\
\widetilde{\mathbb{H}}_{\kappa}^{(s_1,s_2)}(X)^2&=\widetilde{H}_{\kappa}^{s_1}(X)\times \widetilde{{H}}_{\kappa}^{s_2}(X), \quad X=\mathbb{R}_{\pm},
\end{aligned}
\en
for all $s_1,s_2\in\mathbb{R}$ and $\kappa\in\mathbb{N}_0 \cup \{\infty\}$.

To obtain our final result Theorem~\ref{main}, we need two lemmas. The first lemma shows the mapping properties of $\bm a_j(x,D) $ between anisotropic Sobolev spaces.

\begin{lemma}\label{lem:boundness}
(1) The pseudodifferential operator $\bm a_j (x,D)$ is continuous from $\mathbb{H}_{\kappa}^{(s-3/2,s-1/2)}(\mathbb{R})^2$ to $\mathbb{H}_{\kappa}^{(s+3/2+j,s+1/2+j)}(\mathbb{R})^2$, for all $s\in \mathbb{R},\,\kappa \in \mathbb{N}_0 \cup \{\infty\},\,j\in\mathbb{N}_0$.

(2) The symbol $\bm a_j(x,\xi)$ has the expansion
\be
\label{expan10}
\bm a_j(x,\xi)=\sum_{m=0}^{M-1} \bm a_{j,m} (x,\xi)+\bm a_{j,\mathrm{rem},M}(x,\xi),
\en
for all $j\in \mathbb{N}_0,M\in\mathbb{N}_+$, where
\ben
\bm a_{j,m}(x,\xi)=\frac{x^m}{m!}\begin{pmatrix}
\pa_x^m a_{j,11}(0,1)|\xi|^{-3} & \pa_x^ma_{j,12}(0,1)|\xi|^{-3} \\ \pa_x^ma_{j,21}(0,1) |\xi|^{-3}  & \pa_x^ma_{j,22}(0,1)|\xi|^{-1}
\end{pmatrix}\xi^{-j},
\enn
with $a_{j,kl}$ denoting the $(k,l)$ entry of $\bm a_j$.
The pseudodifferential operator $a_{j,\mathrm{rem},M}(x,D)$ is continuous from $\mathbb{H}_{\infty}^{(s-3/2,s-1/2)}(\mathbb{R})^2$ to $\mathbb{H}_{\infty}^{(s+3/2+M,s+1/2+M)}(\mathbb{R})^2$, for all $s\in\mathbb{R}$.
\end{lemma}

\begin{proof}
    The first assertion follows by applying
\cite[Theorem~1.12]{CD01} to each entry of the symbol
and using the continuous embeddings between the
corresponding Sobolev spaces.
The case $\kappa=\infty$ follows from the estimates
for all finite $\kappa$. Since $\bm a_j$ satisfies the parity conditions (\ref{pair-condition}), the second part follows by applying the Taylor expansion and weighted remainder estimates \cite[Lemma B.6.4]{CDD03} entrywise.
\end{proof}

We next use the Wiener--Hopf method~\cite{E81}
to determine the endpoint singularities of the
constant-coefficient model obtained by freezing
the leading coefficients at $x=0$.
The lower-order correction in the $(2,2)$-entry
is chosen to allow an explicit triangular factorization.

\begin{lemma} \label{lem:prin}
Let ${\bm A}^{\infty}=\bm a^{\infty}(D)$ be a $2\times2$ system of  pseudodifferential operators with the symbol
\ben
\label{inftysymbol}
\bm a^{\infty}(\xi)=\begin{pmatrix}
{c}_1(0)\Lambda^{-3/2} &  {c}_2(0)\Lambda^{-3/2} \\  {c}_3(0)\Lambda^{-3/2} & {c}_4(0)\Lambda^{-1/2}+  \frac{{c}_2(0){c}_3(0)}{{c}_1(0)}\Lambda^{-3/2}
\end{pmatrix} ,\quad \Lambda(\xi)=\xi^2+1.
\enn
Then the system of pseudodifferential equations 
\be
\label{psde}
\bm p_+ {\bm A}^{\infty} \bm \phi=\bm g,\quad \bm g\in  \mathbb{H}_{\kappa}^{(3/2+K,1/2+K)}(\mathbb{R}_+)^2,\,\quad \kappa,K\in \mathbb{N}_+,\,\,1\leq K \leq \kappa,
\en
has a unique solution $\bm \phi \in \widetilde{\mathbb{H}}_{\kappa}^{(-3/2,-1/2)}(\mathbb{R}_+)^2$ of the form
\be
\label{expan2}
\bm \phi =\overline{\mathbb{T}}_0 \bm \phi_0 +\sum_{k=1}^{K-1} \overline{\mathbb{T}}_k\bm \phi_k + \overline{\bm \phi}_{\mathrm{rem},K}, \en  
where
\be
\label{base}
\bm \phi_0(x)=\begin{pmatrix} D_x[x_+^{-1/2}] \\ x_+^{-1/2} \end{pmatrix}e^{-x},\quad\bm \phi_k(x)= \begin{pmatrix}
x_+^{-3/2+k} \\x_+^{-1/2+k} \end{pmatrix}e^{-x}, \,\, k\geq 1,
\en
and $\overline{\bm \phi}_{\mathrm{rem},K} \in \widetilde{\mathbb{H}}_{\kappa}^{(-3/2+K,-1/2+K)}(\mathbb{R}_+)^2$. Here,
 $\overline{\mathbb{T}}_k$ are constant upper triangular matrices, $x_+^s$ taking value $x^s$ on $\mathbb{R}_+$, 0 on $\mathbb{R}_-$, and $D_x[\,\cdot\,]$ denotes the distributional derivative satisfying for $f\in \mathcal{S}^{\prime}(\mathbb{R})$:
 \be
 \label{distribution}
(D_x[f],\varphi)=-(f,\varphi^{\prime}),\quad\forall \varphi\in\mathcal{S}(\mathbb{R}),
 \en
 where $(\cdot,\cdot)$ denotes the distributional duality
pairing between $\mathcal S'(\mathbb R)$ and
$\mathcal S(\mathbb R)$.
\end{lemma}
\begin{proof}
 Let $\bm l_{\bm g}\in \mathbb{H}_{\kappa}^{(3/2+K,1/2+K)}(\mathbb{R})^2 \subset \mathbb{H}_0^{(3/2+K,1/2+K)}(\mathbb{R})^2$ be an arbitrary extension of $\bm g$. 
 Suppose that $\bm \phi\in \widetilde{\mathbb{H}}_0^{(-3/2,-1/2)}(\mathbb{R}_+)^2$ is a solution of (\ref{psde}).
Then
 \be
 \bm \phi_-=\bm l_{\bm g}-\bm A^{\infty} \bm \phi \in \widetilde{\mathbb{H}}_0^{(3/2,1/2)}(\mathbb{R}_-)^2.
 \en
 We now perform the Wiener-Hopf decomposition of the symbol of $\bm A^{\infty}$: $\bm a^{\infty}(\xi)=\bm a_-^{\infty}(\xi) \bm a_+^{\infty}(\xi)$, with
\be
\label{decom}
\bm a_-^{\infty}(\xi)=\begin{pmatrix}
\sqrt{{c}_1(0)}\Lambda_-^{-3/2} &0 \\ \frac{{c}_3(0)}{\sqrt{{c}_1(0)}}\Lambda_-^{-3/2} & \sqrt{{c}_4(0)}\Lambda_-^{-1/2}
\end{pmatrix},\,\, \bm a_+^{\infty}(\xi)=\begin{pmatrix}
\sqrt{{c}_1(0)}\Lambda_+^{-3/2} & \frac{{c}_2(0)}{\sqrt{{c}_1(0)}}\Lambda_+^{-3/2} \\0& \sqrt{{c}_4(0)}\Lambda_+^{-1/2}
\end{pmatrix},
\en
where $\Lambda_{\pm}(\xi)=\xi \pm i$. Then the pseudodifferential equation (\ref{psde}) becomes
\be
\bm a^{\infty}_+(\xi)\widetilde{\bm \phi}(\xi)+[\bm a_-^{\infty}(\xi)]^{-1} \widetilde{\bm {\phi}}_-(\xi)=[\bm a_-^{\infty}(\xi)]^{-1}\widetilde{\bm l_{\bm g}}(\xi).
\en
Based on the Wiener-Hopf decomposition and \cite[Theorem 4.4]{E81}, we know $\mathscr{F}^{-1}[\bm a^{\infty}_+\widetilde{\bm \phi}]$, $\mathscr{F}^{-1}\{[\bm a_-^{\infty}]^{-1} \widetilde{\bm {\phi}}_-\}$ and $\mathscr{F}^{-1}\{[\bm a_-^{\infty}]^{-1}\widetilde{\bm l_{\bm g}}\}$ belong to $\widetilde{\mathbb{H}}_0^{(0,0)}(\mathbb{R}_+)^2$, $\widetilde{\mathbb{H}}_0^{(0,0)}(\mathbb{R}_-)^2$ and ${\mathbb{H}}_0^{(0,0)}(\mathbb{R})^2$, respectively. 
From \cite[Chapter 7]{E81}, we obtain the unique solvability of (\ref{psde}), and 
\be
\mathscr{F}^{-1}[\bm a^{\infty}_+(\xi)\widetilde{\bm \phi}(\xi)]=\bm \Pi_+\mathscr{F}^{-1}\{[\bm a_-^{\infty}(\xi)]^{-1}\widetilde{\bm l_{\bm g}}(\xi)\},
\en
where the projection $\bm \Pi_+$ is given by $\bm \Pi_+=\bm e_+ \bm p_+$, $\bm e_+$ denoting the zero-extension operator from $\mathbb{R}_+$ to $\mathbb{R}$.
More precisely, independently of the choice of $\bm l_{\bm g}$, $\bm \phi$ can be represented by
\be
\label{expan3}
\begin{aligned}
\bm \phi(x) &=[\bm a^{\infty}_+(D)]^{-1} \bm \Pi_+[(\bm a^{\infty}_-(D))^{-1}\bm l_{\bm g}](x)  \\
&=\sum_{k=1}^{K} \mathscr{F}^{-1}\{\Lambda_+^{-k}(\xi)[\bm a_+^{\infty}(\xi)]^{-1}  \bm v_k \}(x)+\overline{\bm \phi}_{\mathrm{rem},K}(x),
\end{aligned}
\en
where
\be
\label{phirem}
\overline{\bm \phi}_{\mathrm{rem},K}(x) = [ \widehat{\bm a}_+^{\infty}(D)]^{-1}\bm \Pi_+[( \widehat{\bm a}_-^{\infty}(D))^{-1} {\bm l_{\bm g}} ] (x),
\en
with some constant vectors $\bm v_k=(v_{k1},v_{k2})^{\top}$, and $ \widehat{\bm a}_{\pm}^{\infty}(\xi)=\Lambda_+^{\pm K} (\xi)\bm a_{\pm}^{\infty}(\xi)$. Here, operations involving $\Lambda_+$ are regarded as scalar multiplication. Note that
\be
\label{formulaif}
\begin{aligned}
    \mathscr{F}^{-1}(\Lambda_+^{1/2})(x)&=\frac{e^{i\frac{\pi}{4}}}{\Gamma(1/2)} D_x[x_+^{-1/2}]e^{-x},\\ \mathscr{F}^{-1}(\Lambda_+^{1/2-k})(x)&=\frac{e^{-i\frac{\pi}{2}(k-\frac{1}{2})}}{\Gamma(k-1/2)} x_+^{-3/2+k}e^{-x},\,\,k\in\mathbb{N}_+,
\end{aligned}
\en
we immediately obtain the expressions of the first $K$ terms in (\ref{expan2}). Finally, by the boundedness of $\bm\Pi_+$ on
$\mathbb H_\kappa^{(0,0)}(\mathbb R)^2$
and the mapping properties of the Fourier multipliers
\cite[Theorems~1.12,~1.13 and Lemma~1.14]{CD01},
we deduce from~(\ref{expan3}) and~(\ref{phirem}) that
$\bm\phi\in
\widetilde{\mathbb H}_\kappa^{(-3/2,-1/2)}
(\mathbb R_+)^2$
and
$\overline{\bm\phi}_{\mathrm{rem},K}\in
\widetilde{\mathbb H}_\kappa^{(-3/2+K,-1/2+K)}
(\mathbb R_+)^2$,
respectively.
\end{proof}

The following theorem presents the singularity expansion near 0 of the solution $\bm \phi$ to pseudodifferential equation (\ref{psdeoriginal}) when the right-hand side $\bm g$ is sufficiently smooth.

\begin{theorem}
\label{main}
Consider the system of pseudodifferential equations on $\mathbb{R}_+$
\be
\label{psde2}
\bm p_+ \widetilde{\bm A}  \bm \phi=\bm g,\quad \bm g\in C^{\infty}(\overline{\mathbb{R}}_+)^2\cap \mathbb{H}_{\infty}^{(3/2+K,1/2+K)}(\mathbb{R}_+)^2,\,K\in \mathbb{N}_+.
\en
Let $\bm \phi=(\phi_1,\,\phi_2)^{\top}\in \widetilde{\mathbb{H}}_{\infty}^{(-3/2,-1/2)}(\mathbb{R}_+)^2$ be a solution of (\ref{psde2}). Then it has the form 
\be
\label{expan4}
\bm \phi =\sum_{k=0}^{K-1} {\mathbb{T}}_k \bm \phi_k +\bm\phi_{\mathrm{rem},K}, 
\en
with $\bm \phi_k=(\phi_{k1},\phi_{k2})^{\top}$ defined in (\ref{base}), ${\bm \phi}_{\mathrm{rem},K} \in \widetilde{\mathbb{H}}_{\infty}^{(-3/2+K,-1/2+K)}(\mathbb{R}_+)^2$, and ${{\mathbb{T}}_k}$ are constant upper triangular matrices.
\end{theorem}
\begin{proof}
The proof of this result follows analogous to \cite{CDD03}, see Appendix~\ref{sec:appendixA} for more details.
\end{proof}

The asymptotic expansion~(\ref{expan4}) allows the endpoint
singularities of the densities to be explicitly factored out,
yielding smooth coefficient functions, as established in the
following corollary.

\begin{corollary}
\label{cor:weighted_density}
Under the assumptions of Theorem~\ref{main}, suppose that
$\bm g\in\mathbb H_\infty^{(3/2+K,1/2+K)}
(\mathbb R_+)^2$ for all $K\in\mathbb N_+$.
Then the densities admit the representations
\be
\label{expan9}
\phi_1=\varphi_1 D_x[x_+^{-1/2}],
\qquad
\phi_2=\varphi_2 x_+^{-1/2},
\en
where $\varphi_1,\varphi_2
\in C^\infty(\overline{\mathbb R_+})$.
\end{corollary}

\begin{proof}
Using the distributional identity
$xD_x[x_+^{-1/2}]=-x_+^{-1/2}/2$,
we rewrite~(\ref{expan4}) as
\[
\phi_1=\varphi_{1,K}(x)D_x[x_+^{-1/2}]+r_{1,K}(x),
\qquad
\phi_2=\varphi_{2,K}(x)x_+^{-1/2}+r_{2,K}(x),
\]
where $\varphi_{1,K},\varphi_{2,K}
\in C^\infty(\overline{\mathbb R_+})$
and $\bm\phi_{\mathrm{rem},K}=(r_{1,K},r_{2,K})^\top$.
For any $m\in\mathbb N_+$, taking $K\geq m+3$,
the Sobolev embedding theorem \cite{G08} and the support properties
of the remainders yield $r_{j,K}\in C^m(\mathbb R)$
with $r_{j,K}^{(\ell)}(0)=0$ for $0\leq\ell\leq m$,
$j=1,2$.
Hence, (\ref{expan9}) holds with
\[
\varphi_1(x)=\varphi_{1,K}(x)-2x^{3/2}r_{1,K}(x),
\qquad
\varphi_2(x)=\varphi_{2,K}(x)+x^{1/2}r_{2,K}(x),
\]
both belonging to $C^m(\overline{\mathbb R_+})$.
Noting that $-2x\phi_1(x)=\varphi_1(x)x^{-1/2}$
and $\phi_2(x)=x^{-1/2}\varphi_2(x)$ for $x>0$,
both functions are independent of $K$.
The desired conclusion follows from the arbitrariness of $m$.
\end{proof}

\begin{remark}
\label{finitepart}
The first component of the leading singularity in (\ref{expan9}) is a distribution.
All layer potentials involving this component are understood
in the duality-pairing sense.
Let $T_b$ denote the truncation of
$D_x(x_+^{-1/2})$ to an endpoint interval $[0,b]$,
defined by the following finite-part formula.
For a smooth function $h$ and a test function
$\eta\in C_0^\infty(\mathbb R)$, integration by parts gives
\[
\begin{aligned}
\langle hT_b,\eta\rangle
&=
\lim_{\epsilon\to0}
\left[
\frac{h(0)\eta(0)}{\sqrt{\epsilon}}
-\frac12\int_\epsilon^b
\frac{h(x)\eta(x)}{x^{3/2}}\,dx
\right]\\
&=
-\int_0^b
\frac{h(x)\eta'(x)+h'(x)\eta(x)}{\sqrt x}\,dx
+\frac{h(b)\eta(b)}{\sqrt b}.
\end{aligned}
\]
In numerical implementations we therefore use this
integration-by-parts formula and never evaluate
$D_x(x_+^{-1/2})$ pointwise; see Section~\ref{sec:4}.
\end{remark}

To end this section, we derive an asymptotic expansion of the
total field $u^{\mathrm{tot}}=u+u^{\mathrm{inc}}$ near the
endpoints of $\Gamma$ for a given incident plane wave
$u^{\mathrm{inc}}(\bm x)=e^{ik(\bm x,\bm d_{\mathrm{inc}})},\,
\bm d_{\mathrm{inc}}=(\cos\theta_{\mathrm{inc}},\,\sin\theta_{\mathrm{inc}})^{\top}$,
where the scattered field $u$ satisfies
\be \label{scatteredeqa}
\begin{cases}
    \Delta^2 u-k^4u=0 & \mbox{in}\quad \Omega_{\Gamma},\\
    \gamma_0u=-\gamma_0u^{\mathrm{inc}},\quad
    \gamma_1u=-\gamma_1u^{\mathrm{inc}} & \mbox{on}\quad \Gamma.
\end{cases}
\en

\begin{theorem}
\label{thm:total-singularity}
Let $u\in H^2_{\mathrm{loc}}(\Omega_{\Gamma})$ be the
scattered field satisfying~(\ref{scatteredeqa}).
Choose smooth local coordinates $\bm x=(x_1,x_2)^{\top}$ centered
at either endpoint of $\Gamma$ and orthonormal there,
such that the two open-arc faces correspond to
$\theta=\pm\pi$ in the associated polar coordinates
$(r,\theta)$. The transformed total field is denoted by
the same notation.
Then, for every integer $K\geq2$, there exist a smooth
function $u_{\mathrm{reg},K}$, angular functions
$\Phi_l\in C^\infty([-\pi,\pi])$, $l=1,\ldots,K$,
and a remainder $u_{\mathrm{rem},K}\in C^{K+1}$,
flat of order $K$ at the origin, such that
\be \label{scaexp}
u^{\mathrm{tot}}(r,\theta)
=u_{\mathrm{reg},K}(r,\theta)
+\sum_{l=1}^{K}r^{l+1/2}\Phi_l(\theta)
+u_{\mathrm{rem},K}(r,\theta).
\en
\end{theorem}

\begin{proof}
The total field $u^{\mathrm{tot}}$ satisfies
\be \label{totaleqa}
\begin{cases}
    \Delta^2u^{\mathrm{tot}}-k^4u^{\mathrm{tot}}=0
    & \mbox{in}\quad \Omega_{\Gamma},\\
    \gamma_0u^{\mathrm{tot}}=0,\quad
    \gamma_1u^{\mathrm{tot}}=0
    & \mbox{on}\quad \Gamma.
\end{cases}
\en
After localization and smooth straightening of the open arc,
the transformed fourth-order elliptic problem has smooth coefficients
and complementing boundary conditions, and its associated
variational form is coercive.
Thus, the conclusion follows from
\cite[Corollary C.6.5]{CDD03}.
\end{proof}

We next determine the leading singular term of~(\ref{scaexp}).
Taking $K=4$ and using the regularity and flatness of
$u_{\mathrm{rem},4}$, we have
\[
\pa_{\bm x}^{\alpha}
\left(
\sum_{l=2}^{4}r^{l+1/2}\Phi_l(\theta)
+u_{\mathrm{rem},4}
\right)
=O(r^{5/2-|\alpha|}),
\qquad |\alpha|\leq4.
\]
As both the total field and its gradient vanish on the
two open-arc faces, it follows that
\[
\begin{aligned}
0&=u_{\mathrm{reg},4}(-r,0)
+r^{3/2}\Phi_1(\pm\pi)+O(r^{5/2}),\\
0&=\pa_{x_2}u_{\mathrm{reg},4}(-r,0)
-r^{1/2}\Phi_1'(\pm\pi)+O(r^{3/2}).
\end{aligned}
\]
Expanding the smooth terms at the origin and comparing
the coefficients of equal powers of $r$, we obtain
\[
\Phi_1(\pm\pi)=\Phi_1'(\pm\pi)=0,
\qquad
u_{\mathrm{reg},4}(0)=0,\quad
\nabla u_{\mathrm{reg},4}(0)=0.
\]
Consequently, Taylor's formula yields
$u_{\mathrm{reg},4}(\bm x)=O(r^2)$.

As the local coordinates are orthonormal at the origin,
the fourth-order part of the transformed operator coincides
with $\Delta_{\bm x}^2$ at the origin. By smoothness,
its coefficients differ from those of $\Delta_{\bm x}^2$
by $O(r)$ as $r\to0$.
Substituting~(\ref{scaexp}) into the transformed equation
and using the above estimates yields
$\Delta_{\bm x}^2
\bigl(r^{3/2}\Phi_1(\theta)\bigr)=O(r^{-3/2})$.
On the other hand, a direct calculation in polar coordinates
gives
\[
\Delta_{\bm x}^2\bigl(r^{3/2}\Phi_1(\theta)\bigr)
=r^{-5/2}
\left(\pa_\theta^2+\frac14\right)
\left(\pa_\theta^2+\frac94\right)\Phi_1(\theta).
\]
It follows that $\Phi_1$ satisfies
\be
\label{angularcrack}
\left(\pa_\theta^2+\frac14\right)
\left(\pa_\theta^2+\frac94\right)\Phi_1=0,
\qquad
\Phi_1(\pm\pi)=\Phi_1'(\pm\pi)=0.
\en
Solving~(\ref{angularcrack}), we obtain
$\Phi_1(\theta)=A\Psi_1(\theta)+B\Psi_2(\theta)$,
where $A,B\in\mathbb C$ and
\be
\label{angularmodes}
\Psi_1(\theta)
=\cos\frac{3\theta}{2}+3\cos\frac{\theta}{2},
\qquad
\Psi_2(\theta)
=\sin\frac{3\theta}{2}+\sin\frac{\theta}{2}.
\en
Combining this result with the estimate for the regular
part, we arrive at
\be
\label{scaexpleading}
u^{\mathrm{tot}}(r,\theta)
=r^{3/2}\bigl[A\Psi_1(\theta)+B\Psi_2(\theta)\bigr]
+O(r^2).
\en
The leading angular modes agree with those of the static
biharmonic problem~\cite[(1.12)]{FHV98}.
The leading-order asymptotic behavior of the total field
in~(\ref{scaexpleading}) will be verified numerically
in Example~2 of Section~\ref{sec:5}.

\section{Numerical implementation}
\label{sec:4}

In light of the theoretical results, this section is designed to propose a new weighted BIE system to treat the endpoint singularities explicitly and present the main discretization strategies for the numerical evaluation of the resulted BIOs.

\subsection{Weighted boundary integral equations}
\label{sec:4.1}

\begin{figure}[ht]
  \centering
  \includegraphics[trim=0 20bp 0 0,clip,scale=0.3]{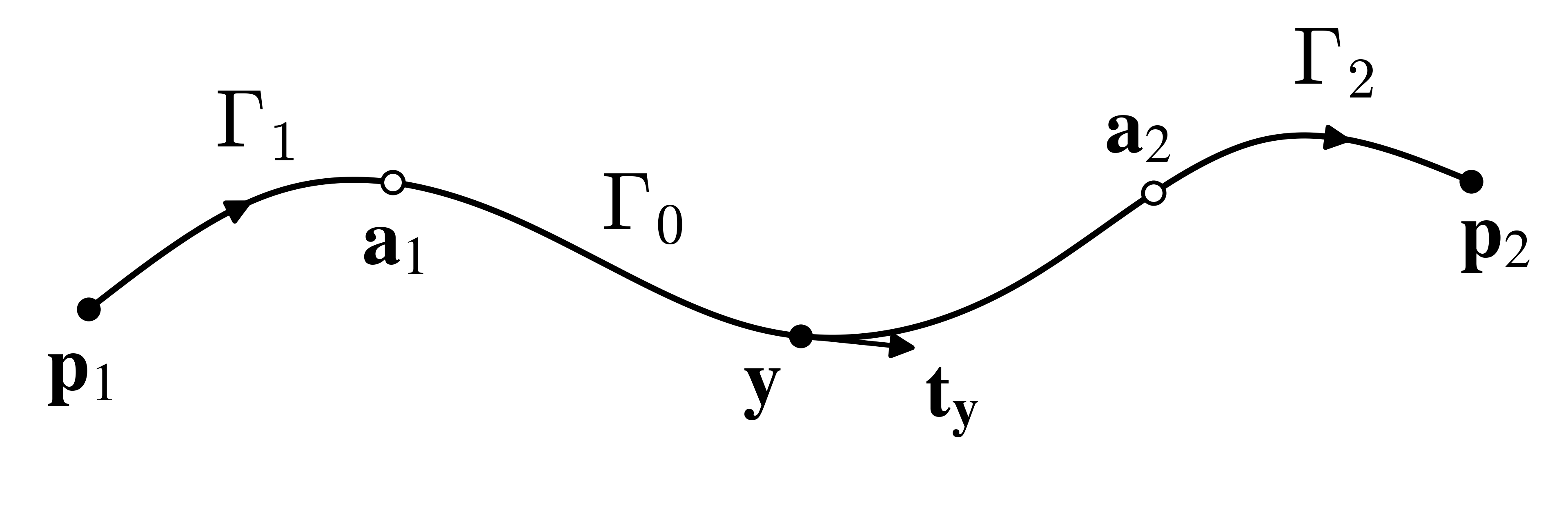}
  \caption{The partition of $\Gamma$.}
  \label{curve2}
\end{figure}

We first use the singularity analysis of the densities
in Section~\ref{sec:3.2} to construct weighted versions of
the BIE system~(\ref{bie1}) and Green's representation
formula~(\ref{represent}).
Let $\bm p_i, \,i=1,2$ be the two endpoints of $\Gamma$, and let $\Gamma_i$ denote the
portion of $\Gamma$ in a neighborhood of $\bm p_i$. 
As illustrated in Figure~\ref{curve2}, $\Gamma$ is partitioned
into three subarcs
$\Gamma=\Gamma_1\cup\Gamma_0\cup\Gamma_2$. 
For $i=1,2$, let $\bm a_i$ denote the artificial interface
point between $\Gamma_i$ and $\Gamma_0$.
The unit tangent vector $\bm t_{\bm y}$ is oriented
from $\bm p_1$ to $\bm p_2$.
Let $d_i(\bm y)$ denote the arclength distance from $\bm p_i$
to $\bm y$ along $\Gamma_i$.
Following a weighting strategy similar to that
of~\cite{BL12,BXY21}, we introduce positive weight functions
$w_i$ on $\Gamma_i$ such that $w_i/\sqrt{d_i}$ extends
smoothly to $\bm p_i$.
For smooth boundary data, (\ref{expan9}) yields the local representations
\be
\label{expan5}
\phi_1={\varphi}_1 D_{s}[\frac{1}{w_i}],\qquad
\phi_2=\frac{{\varphi}_2} {w_i}
\quad \text{on } \Gamma_i,\quad i=1,2,
\en
where ${\varphi}_1,{\varphi}_2\in
C^{\infty}(\overline{\Gamma_i})$. Here $D_s$ denotes distributional differentiation
with respect to arclength parameter $s$.

To construct the weighted boundary integral operators,
we define a piecewise weight function on $\Gamma$ by
\be \label{weifun}
w(\bm y)=
\begin{cases}
w_i(\bm y), & \bm y\in\Gamma_i,\quad i=1,2,\\
1,         & \bm y\in\Gamma_0.
\end{cases}
\en
At $\bm a_i$, the values of $w_i$ and the corresponding
weighted densities are taken from $\Gamma_i$, $i=1,2$. Let $\varphi_{j,i}=\varphi_j|_{\Gamma_i}$ denote the unknown weighted in 
$\Gamma_i$ for $j=1,2$ and $i=0,1,2$. Applying the integration-by-parts formula in Remark~\ref{finitepart}
yields the following weighted operators acting on the first density

\be
\label{wop2}
\begin{aligned}
\bm S^w[\varphi_1](\bm x)
={}
&\sum_{i=1}^{2}(-1)^i
\int_{\Gamma_i}
\frac{1}{w_i(\bm y)}{
[G_{\bm t_{\bm y}}(\bm x,\bm y)\varphi_{1,i}(\bm y)+G(\bm x,\bm y)
\partial_{\bm t_{\bm y}}\varphi_{1,i}(\bm y)]}
\,ds_{\bm y}\\
&+\sum_{i=1}^{2}
\frac{
G(\bm x,\bm a_i)\varphi_{1,i}(\bm a_i)}
{w_i(\bm a_i)} 
+\int_{\Gamma_0}
G(\bm x,\bm y)\varphi_{1,0}(\bm y)\,ds_{\bm y},\qquad \bm x\in\Gamma.
\end{aligned}
\en

\be
\label{wop3}
\begin{aligned}
\bm K^{*,w}[\varphi_1](\bm x)
={}&\sum_{i=1}^{2}(-1)^i
\int_{\Gamma_i}
\frac{1}{w_i(\bm y)}
\Big[
G_{\bm t_{\bm y}\bm n_{\bm x}}(\bm x,\bm y)
\varphi_{1,i}(\bm y)
+
G_{\bm n_{\bm x}}(\bm x,\bm y)
\partial_{\bm t_{\bm y}}\varphi_{1,i}(\bm y)
\Big]\,ds_{\bm y}\\
&+\sum_{i=1}^{2}
\frac{
G_{\bm n_{\bm x}}(\bm x,\bm a_i)
\varphi_{1,i}(\bm a_i)}
{w_i(\bm a_i)}
+\int_{\Gamma_0}
G_{\bm n_{\bm x}}(\bm x,\bm y)
\varphi_{1,0}(\bm y)\,ds_{\bm y},
\qquad \bm x\in\Gamma.
\end{aligned}
\en
The weighted operators acting on $\phi_2$ are defined by
\be
\label{wop1}
\bm K^w[\varphi_2]
=\bm K\!\left[\frac{\varphi_2}{w}\right],
\qquad
\bm N^w[\varphi_2]
=\bm N\!\left[\frac{\varphi_2}{w}\right].
\en

Hence, BIE~(\ref{bie1}) becomes
\be
\label{weightedbie}
\bm A^w\bm\varphi=\bm F,
\qquad
\bm A^w=
\begin{pmatrix}
\bm S^w & \bm K^w\\
\bm K^{*,w} & \bm N^w
\end{pmatrix},
\qquad
\bm\varphi=
\begin{pmatrix}
\varphi_1\\
\varphi_2
\end{pmatrix},
\qquad
\bm F=
\begin{pmatrix}
u_D\\
u_N
\end{pmatrix}.
\en
Then the solution $u$ of the scattering problem admits the representation
\be
\label{greenrep}
u(\bm x)
=
\bm V^w[\varphi_1](\bm x)
+
\bm D^w[\varphi_2](\bm x),
\qquad \bm x\in\Omega_\Gamma,
\en
where
$\bm D^w[\varphi_2]=\bm D[\varphi_2/w]$ and
\begin{align*}
\bm V^w[\varphi_1](\bm x)
={}&\sum_{i=1}^{2}(-1)^i
\int_{\Gamma_i}
\frac{1}{w_i(\bm y)}
\Big[
G_{\bm t_{\bm y}}(\bm x,\bm y)\varphi_{1,i}(\bm y)
+
G(\bm x,\bm y)
\partial_{\bm t_{\bm y}}\varphi_{1,i}(\bm y)
\Big]\,ds_{\bm y}\\
&+\sum_{i=1}^{2}
\frac{
G(\bm x,\bm a_i)\varphi_{1,i}(\bm a_i)}
{w_i(\bm a_i)}
+\int_{\Gamma_0}
G(\bm x,\bm y)\varphi_{1,0}(\bm y)\,ds_{\bm y},
\qquad \bm x\in\Omega_\Gamma.
\end{align*}
We note that all kernel functions appearing in these integral
operators are at most weakly singular, and
the weighted unknowns $\varphi_1,\varphi_2$ are smooth on
their respective patches up to the endpoints $\bm p_1,\,\bm p_2$.

\subsection{Chebyshev-based rectangular-polar solver}
\label{sec:4.2}

We then adapt the Chebyshev-based
rectangular-polar integral solver~\cite{BG20} to evaluate the weighted BIE~(\ref{weightedbie}).
The weighted densities are approximated by Chebyshev
polynomials on each patch, while suitable changes of
variables are introduced to account for the endpoint
singularities of the weights.
For clarity, we present the discretization of
$\bm S^w[\varphi_1]$ in detail, as the remaining operators
can be treated analogously.

Let $\bm x(t)$, $t\in[-1,1]$, be a smooth regular
parameterization of $\Gamma$, oriented from
$\bm p_1$ to $\bm p_2$. Divide the parameter interval uniformly into $M$
subintervals, with $M\geq3$:
\ben
\Gamma=\bigcup_{q=1}^{M}\Gamma^q,\qquad
\Gamma^q=
\{\bm x^q(\bar v):\bar v\in[-1,1]\},
\qquad q=1,\ldots,M,
\enn
where
$\bm x^q(\bar v)=\bm x(t_q(\bar v))$ and
$t_q(\bar v)=-1+(2q-1+\bar v)/M$.
We identify the three
subarcs introduced in Section~\ref{sec:4.1} with
$\Gamma_1=\Gamma^1$,
$\Gamma_2=\Gamma^M$ and
$\Gamma_0=\bigcup_{q=2}^{M-1}\Gamma^q$.
The endpoints and artificial interfaces are
given by (see Figure~\ref{curve2})
$\bm p_1=\bm x^1(-1)$,
$\bm p_2=\bm x^{M}(1)$, and
$\bm a_1=\bm x^1(1)=\bm x^2(-1)$,
$\bm a_2=\bm x^M(-1)=\bm x^{M-1}(1)$, respectively.

To obtain a weighted representation of~(\ref{weifun}),
we introduce the weight functions:
\ben
w^q(\bar v):=
\begin{cases}
\sqrt{1+\bar v},&q=1,\\
\sqrt{1-\bar v},&q=M,\\
1,&2\leq q\leq M-1,
\end{cases}\quad \bar v\in[-1,1].
\enn
Setting $\sigma_1=-1$ and $\sigma_M=1$, we obtain
from~(\ref{wop2}) the following parametric representation
of $\bm S^w[\varphi_1]$:
\ben
\label{num1}
\begin{aligned}
\bm S^w[\varphi_1](\bm x)
={}&
\sum_{q\in\{1,M\}}\sigma_q
\int_{-1}^{1}
\frac{1}{w^q(\bar v)}
[G_{\bm t_{\bm y}}(\bm x,\bm x^q(\bar v))
\varphi_1^q(\bar v)J_q(\bar v)
+
G(\bm x,\bm x^q(\bar v))
(\varphi_1^q)'(\bar v)]
\,d\bar v\\
+\frac{1}{\sqrt{2}}
[&G(\bm x,\bm a_1)\varphi_1^1(1)
+G(\bm x,\bm a_2)\varphi_1^M(-1)]
+\sum_{q=2}^{M-1}
\int_{-1}^{1}
G(\bm x,\bm x^q(\bar v))
\varphi_1^q(\bar v)J_q(\bar v)\,d\bar v,
\end{aligned}
\enn
for $\bm x\in \Gamma$, where
$\varphi_r^q(\bar v)
=\varphi_r(\bm x^q(\bar v)),\, r=1,2$ and
$J_q(\bar v)
=\left|\frac{d\bm x^q}{d\bar v}(\bar v)\right|$.

To resolve the endpoint singularity arising from $[w^q(\bar v)]^{-1}$, we introduce the
variable substitution
\be
\label{num-endpoint-map}
\bar v=\eta_q(v)=
\begin{cases}
1-2\cos\bigl(\frac{\pi}{4}(1+v)\bigr),&q=1,\\
2\cos\bigl(\frac{\pi}{4}(1-v)\bigr)-1,&q=M,\\
v,&2\leq q\leq M-1.
\end{cases}
\en
After this change of variables, we obtain
\be
\label{num2}
\bm S^w[\varphi_1](\bm x)
=\sum_{q=1}^{M}I_q(\bm x)+\frac{1}{\sqrt{2}}
[G(\bm x,\bm a_1)\varphi_1^1(1)
+G(\bm x,\bm a_2)\varphi_1^M(-1)],
\en
where
{\small
\ben
\label{num3}
I_q(\bm x)
=
\begin{cases}
\displaystyle
\sigma_q\int_{-1}^{1}
\left[
G_{\bm t_{\bm y}}(\bm x,\hat{\bm x}^q(v))
\hat\varphi_1^q(v)
+
\frac{G(\bm x,\hat{\bm x}^q(v))}
     {J_q(\eta_q(v))}
(\varphi_1^q)'(\eta_q(v))
\right]\hat J_q(v)\,dv,
&q\in\{1,M\},\\
\displaystyle
\int_{-1}^{1}
G(\bm x,\hat{\bm x}^q(v))
\hat\varphi_1^q(v)\hat J_q(v)\,dv,
&\mbox{else}.
\end{cases}
\enn
}%
The transformed quantities are defined by
$\hat{\bm x}^q(v)=\bm x^q(\eta_q(v))$ and 
$\hat\varphi_r^q(v)=\varphi_r^q(\eta_q(v))$ for $r=1,2$.
Using trigonometric identities, the weighted Jacobian can be
evaluated stably as
\be
\label{num-stable-jacobian}
\hat J_q(v)
=
\begin{cases}
J_q(\eta_q(v))\times\displaystyle\frac{\pi}{2}\cos[\frac{\pi}{8}(1+v)],&q=1,\\[2mm]
J_q(\eta_q(v))\times\displaystyle\frac{\pi}{2}\cos[\frac{\pi}{8}(1-v)],&q=M,\\[2mm]
J_q(\eta_q(v)),&2\leq q\leq M-1.
\end{cases}
\en

Now we introduce a discretization scheme to evaluate
$I_q(\bm x)$.
Let
$v_j=\cos\left(\frac{2j+1}{2N}\pi\right),\,
j=0,\ldots,N-1,$
be the $N$ first-kind Chebyshev points.
For a given target $\bm x$ and source patch $\Gamma^q$, we classify each target--source patch interaction into two classes: (i) $\operatorname{dist}(\bm x,\Gamma^q)>\delta$,
and (ii) $\operatorname{dist}(\bm x,\Gamma^q)\leq\delta$,
where $\delta=1/k$ is the wavenumber-dependent distance threshold.
For curved patches, the distance is computed by the golden-section
search \cite[Section 10.2]{PTVF07}.

For both classes of integrals, we approximate the weighted
densities on each patch by Chebyshev expansions
$\varphi_{1,N}^q(\bar v)
=
\sum_{n=0}^{N-1}a_n^qT_n(\bar v)$, 
where $T_n$ denotes the Chebyshev polynomial of the first
kind of degree $n$.
Substituting the first expansion into the expression for
$I_q(\bm x)$ gives
\be
\label{num-near-expansion}
I_q(\bm x)\approx\sum_{n=0}^{N-1}a_n^q I_n^q(\bm x),
\qquad
I_n^q(\bm x)=\int_{-1}^{1}f_n^q(\bm x,v)\,dv,
\en
where
{\small
\ben
f_n^q(\bm x,v)=
\begin{cases}
\displaystyle
\sigma_q\hat J_q(v)
\left[
G_{\bm t_{\bm y}}(\bm x,\hat{\bm x}^q(v))
T_n(\eta_q(v))
+
\frac{G(\bm x,\hat{\bm x}^q(v))}
     {J_q(\eta_q(v))}
T_n'(\eta_q(v))
\right],
&q\in\{1,M\},\\[4mm]
\displaystyle
G(\bm x,\hat{\bm x}^q(v))T_n(v)\hat J_q(v),
&\mbox{else}.
\end{cases}
\enn
}%

The weights of Fej\'er's first quadrature rule of order $Q$
are given by
\be
\label{num-fejer}
\omega_j^{(Q)}
=
\frac{2}{Q}
\left[
1-2\sum_{\ell=1}^{\lfloor Q/2\rfloor}
\frac{\cos\bigl(\ell(2j+1)\pi/Q\bigr)}
     {4\ell^2-1}
\right],
\qquad j=0,\ldots,Q-1.
\en

\textbf{Class (i).}
For $\operatorname{dist}(\bm x,\Gamma^q)>\delta$,
the integrand $f_n^q(\bm x,\cdot)$ is smooth on $[-1,1]$.
Applying Fej\'er's first rule directly at the $N$
Chebyshev points $v_j$ gives
\be
\label{num-far}
I_n^q(\bm x)\approx
\sum_{j=0}^{N-1}f_n^q(\bm x,v_j)\omega_j^{(N)}.
\en

\textbf{Class (ii).}
For $\operatorname{dist}(\bm x,\Gamma^q)\leq\delta$,
the limited smoothness of $G$ and $G_{\bm t_{\bm y}}$
at $\bm x=\bm y$ can reduce the accuracy of direct quadrature.
Following~\cite{BG20}, we introduce a second change of
variables $v=\xi_a(\tau)$ to concentrate the quadrature
nodes near $v=a$, where
$a\in\operatorname*{arg\,min}_{v\in[-1,1]}
\left|\bm x-\hat{\bm x}^q(v)\right|$. 
With $p=8$, define
\[
h_p(s)
=
\left(\frac1p-\frac12\right)
\left(\frac{\pi-s}{\pi}\right)^3
+\frac{s-\pi}{\pi p}+\frac12,
\qquad
H_p(s)
=
\frac{2\pi[h_p(s)]^p}
     {[h_p(s)]^p+[h_p(2\pi-s)]^p}.
\]
The mapping is then given by
\be
\label{num-refinement-map}
\xi_a(\tau)
=
\begin{cases}
\displaystyle
a+\frac{\operatorname{sgn}(\tau)-a}{\pi}
H_p(\pi|\tau|),
&-1<a<1,\\[2mm]
\displaystyle
1-\frac{2}{\pi}
H_p\!\left(\frac{\pi(1-\tau)}{2}\right),
&a=1,\\[2mm]
\displaystyle
-1+\frac{2}{\pi}
H_p\!\left(\frac{\pi(1+\tau)}{2}\right),
&a=-1.
\end{cases}
\en
Applying Fej\'er's first rule in the variable $\tau$ with
$N_{\mathrm{near}}=200$ and setting
\ben
\tau_j
=
\cos\left(\frac{2j+1}{2N_{\mathrm{near}}}\pi\right),
\qquad
v_j^*=\xi_a(\tau_j),
\qquad j=0,\ldots,N_{\mathrm{near}}-1,
\enn
we obtain
\be
\label{num-near}
I_n^q(\bm x)\approx
\sum_{j=0}^{N_{\mathrm{near}}-1}
f_n^q(\bm x,v_j^*)\xi_a'(\tau_j)
\omega_j^{(N_{\mathrm{near}})}.
\en

To complete the discretization of $\bm S^w$, we evaluate
the two interface terms in~(\ref{num2}) using
$\varphi_{1,N}^1(1)=\sum_{n=0}^{N-1}a_n^1$ and
$\varphi_{1,N}^M(-1)=\sum_{n=0}^{N-1}(-1)^n a_n^M$. The same formulas apply to $\bm K^{*,w}$ with $G$
replaced by $G_{\bm n_{\bm x}}$.
In view of (\ref{wop1}), the operators $\bm K^w$ and $\bm N^w$ are discretized
analogously to the weighted Helmholtz single-layer operator~\cite{BG20}.

Collocating both equations in~(\ref{weightedbie}) at the
$MN$ points $\bm x_j^q=\bm x^q(v_j)$ yields a
$2MN\times2MN$ linear system for the Chebyshev coefficients.
Once these coefficients are determined, the weighted
layer potentials $\bm V^w$ and $\bm D^w$ are evaluated
using the same quadrature rules as $\bm S^w$ and
$\bm K^w$, respectively.

\section{Numerical examples}
\label{sec:5}

Now we present several numerical examples to verify the theoretical results and demonstrate the accuracy and efficiency of the proposed BIE solver for solving the biharmonic wave scattering problem by open arcs. All the formulations were implemented in C++ with the resulting linear systems solved by GMRES with a relative residual tolerance of $10^{-12}$. Throughout this section, the relative near-field error
$\epsilon_{\infty}$ is defined as
\be \label{error}
\epsilon_{\infty}:=
\frac{\displaystyle\max_{\bm x\in\mathcal{X}_{\mathrm{obs}}}
|u_{\mathrm{num}}(\bm x)-u_{\mathrm{ref}}(\bm x)|}
{\displaystyle\max_{\bm x\in\mathcal{X}_{\mathrm{obs}}}
|u_{\mathrm{ref}}(\bm x)|}.
\en
Here, $\mathcal{X}_{\mathrm{obs}}=\{(2\cos\theta,\,2\sin\theta)^{\top}
\mid \theta=j\pi/20,\,j=0,1,\ldots,39\}$ denote the set of observation points, $u_{\mathrm{num}}$ denotes the numerical solution and $u_{\mathrm{ref}}$ is the reference solution which is given by the exact solution if available, or taken
as the numerical solution obtained on the finest grid.

\begin{figure}[htbp]
  \centering
  \begin{tabular}{ccc}
  \includegraphics[scale=0.2]{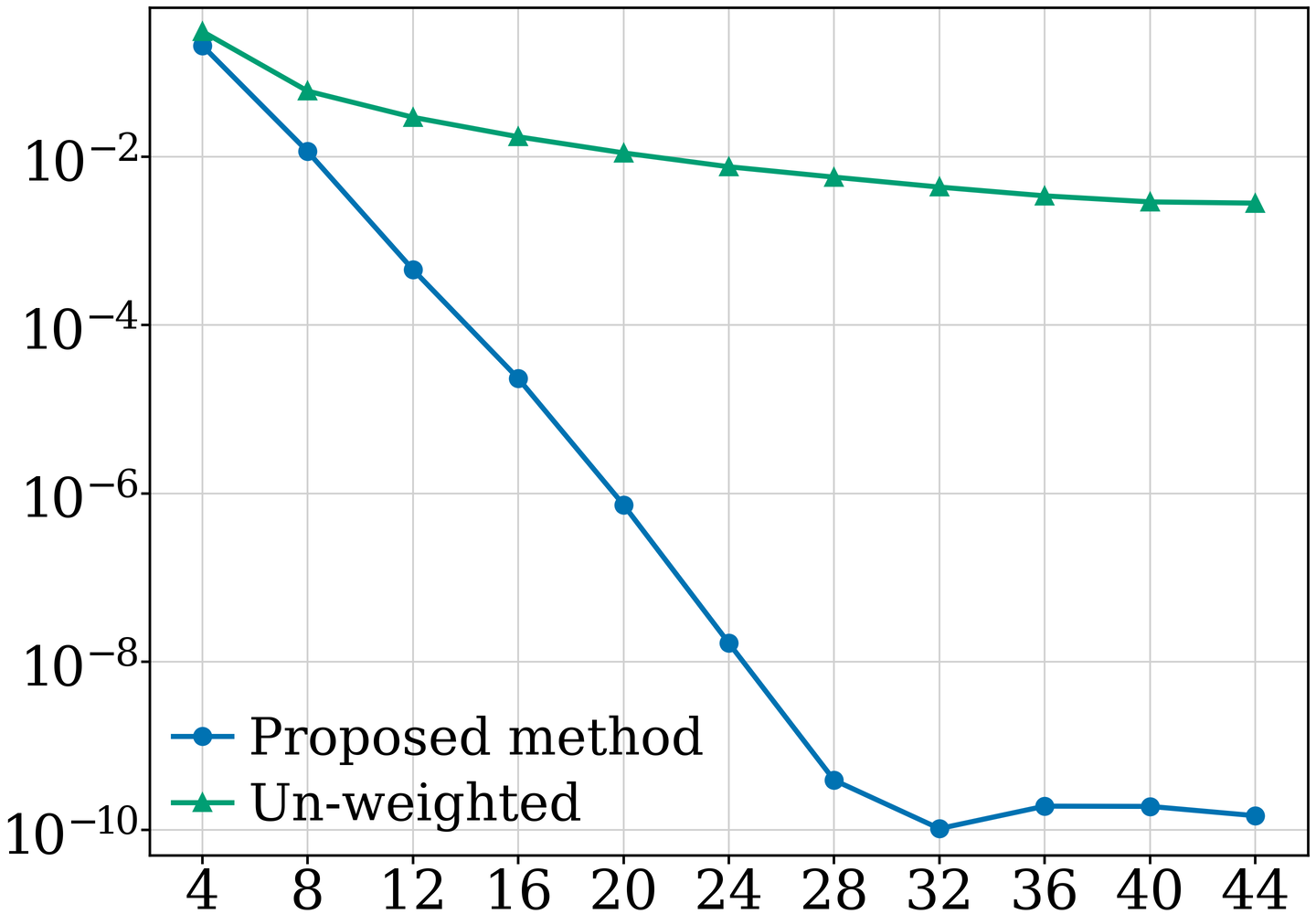} &
  \includegraphics[scale=0.2]{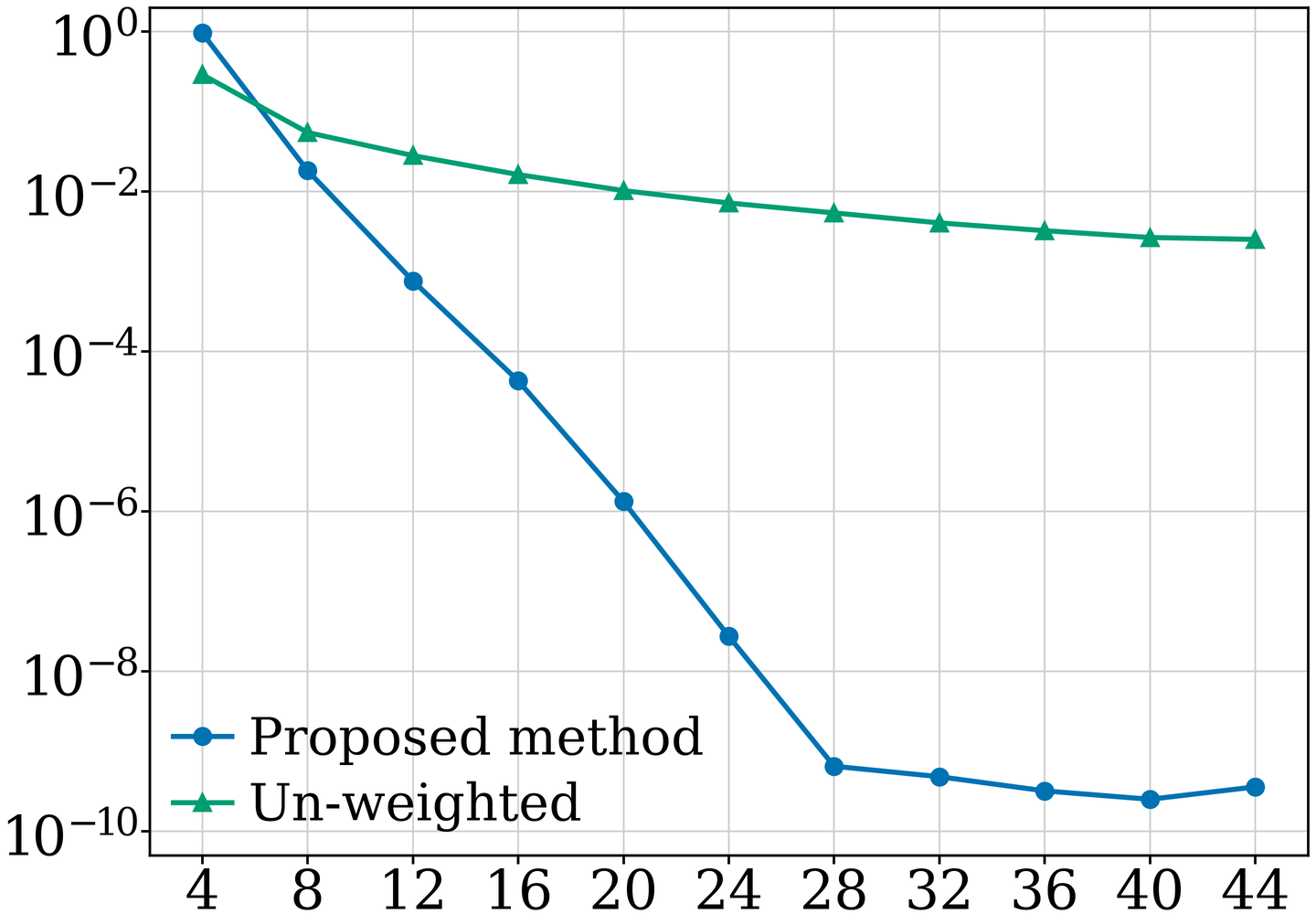} \\
  (a) $k=5$, $M=3$ & (b) $k=10$, $M=5$\\
  \includegraphics[scale=0.2]{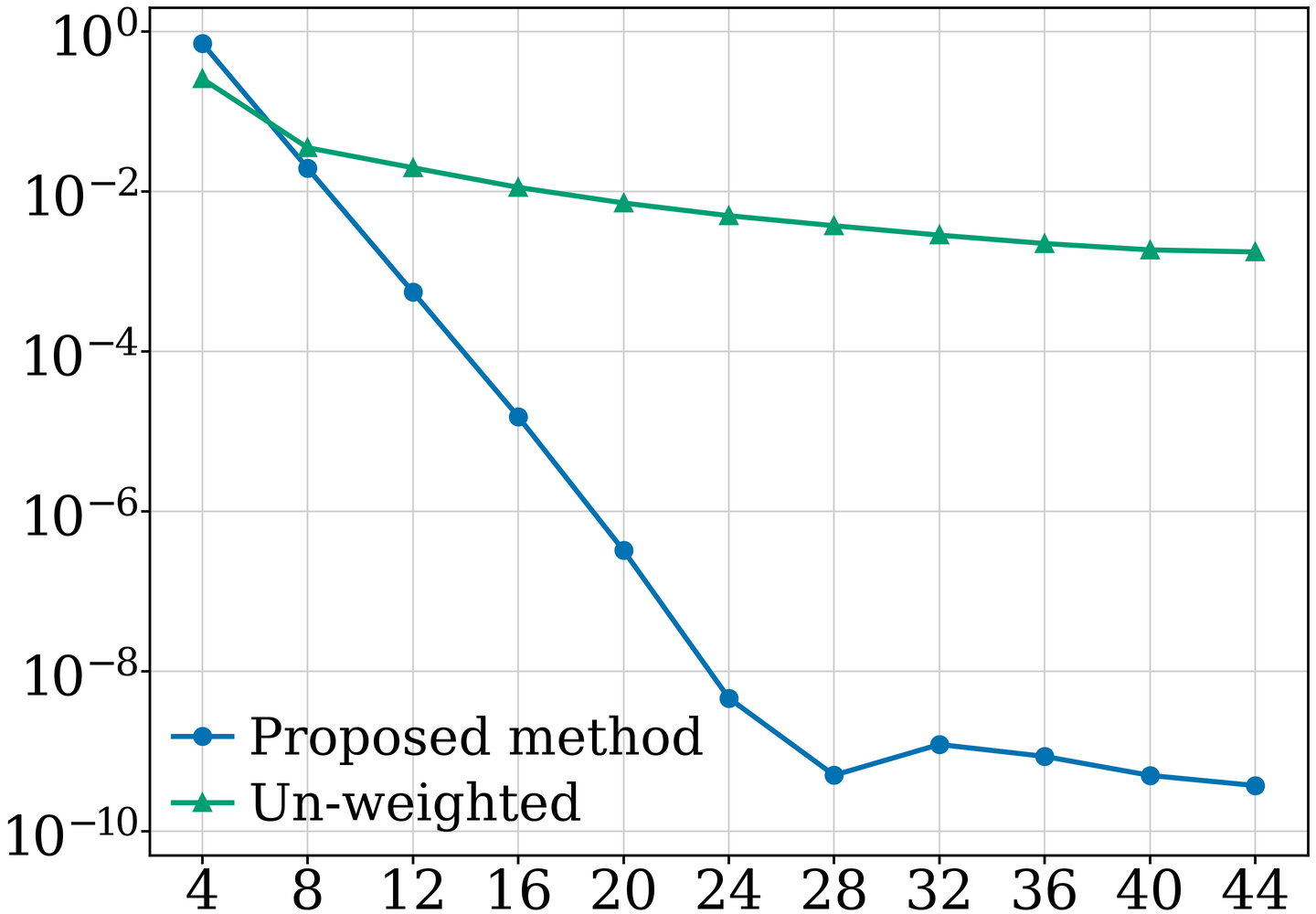} &
  \includegraphics[scale=0.2]{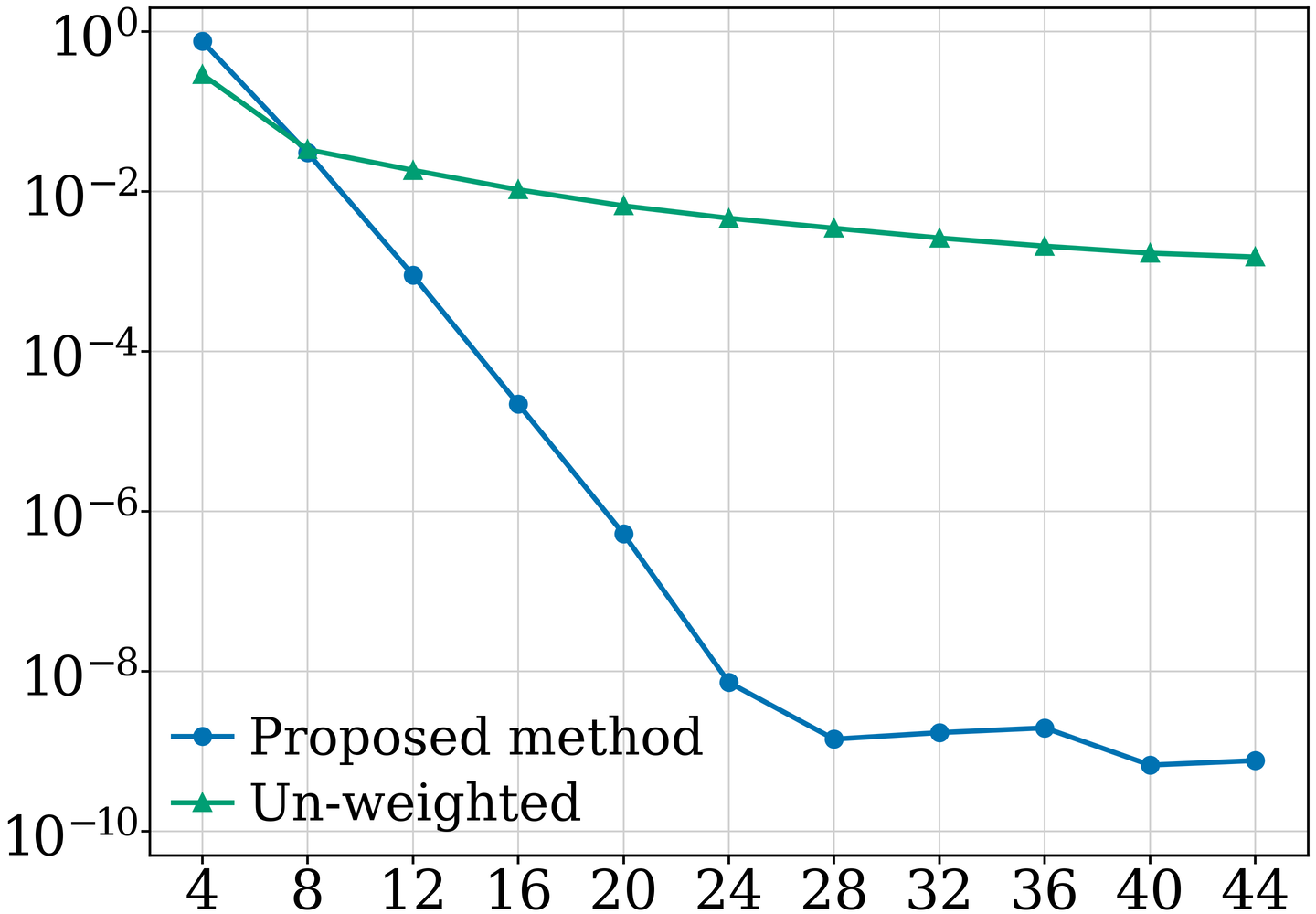} \\
  (c) $k=15$, $M=8$ & (d) $k=20$, $M=10$
\end{tabular}
\caption{Example 1. Relative errors of the proposed method for the biharmonic wave scattering of a plane incidence with $\theta_{\mathrm{inc}}=0$ by a semi-circle arc.}
  \label{fig:semicircle-method-accuracy-four-cases}
\end{figure}

\begin{figure}[!htbp]
\centering
\begin{tabular}{ccc}
  \includegraphics[scale=0.17]{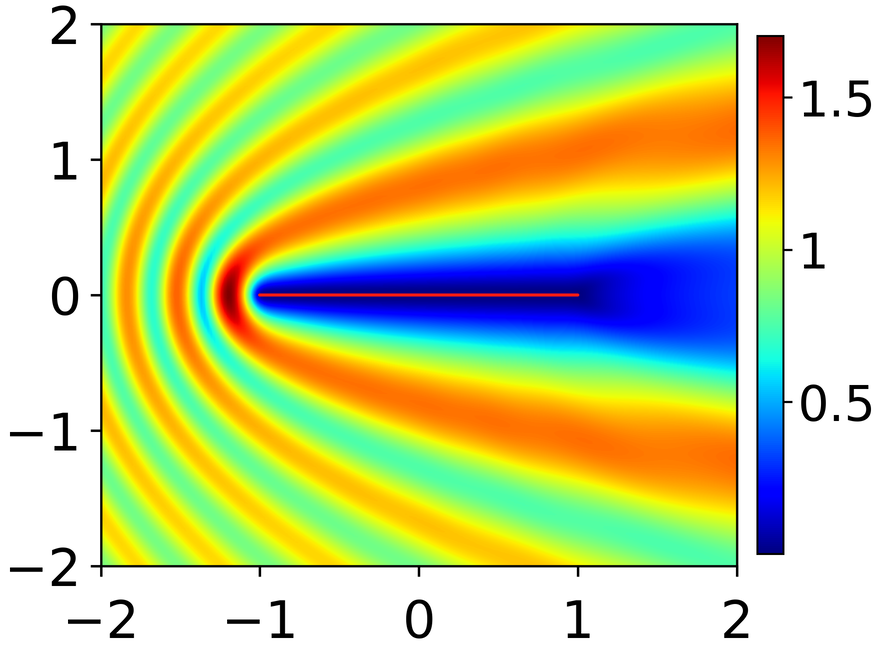} &
  \includegraphics[scale=0.17]{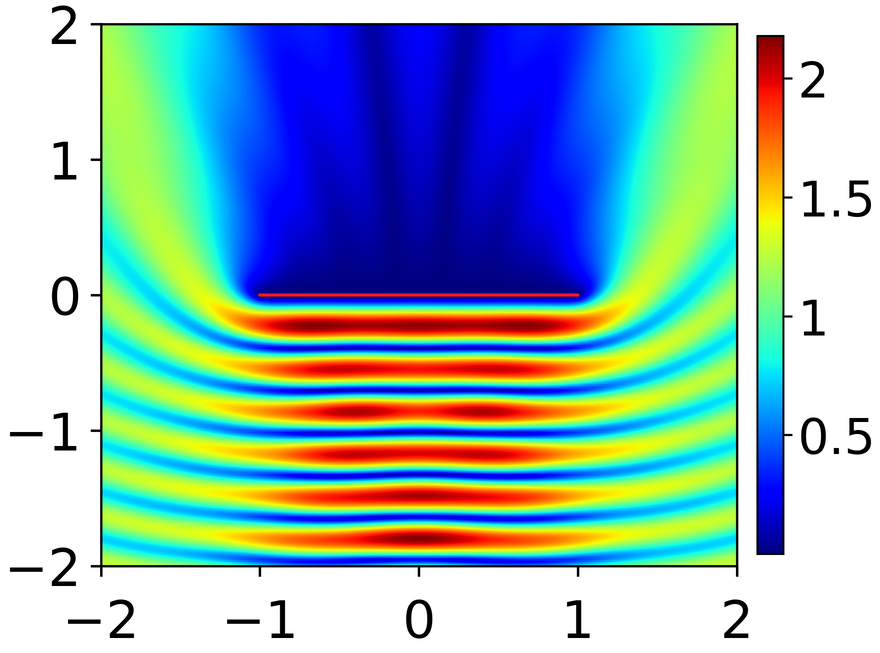} &
   \includegraphics[scale=0.17]{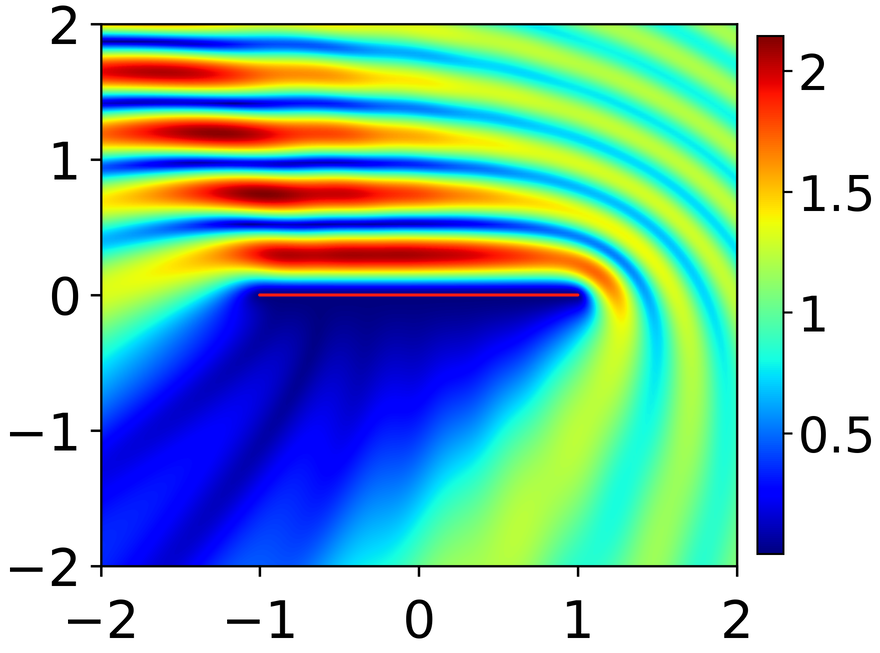}\\
  (a) $|u^{\mathrm{tot}}|$, $\theta_{\mathrm{inc}}=0$ & (b) $|u^{\mathrm{tot}}|$, $\theta_{\mathrm{inc}}=\frac{\pi}{2}$ & (c) $|u^{\mathrm{tot}}|$, $\theta_{\mathrm{inc}}=-\frac{3\pi}{4}$ \\
  \includegraphics[scale=0.17]{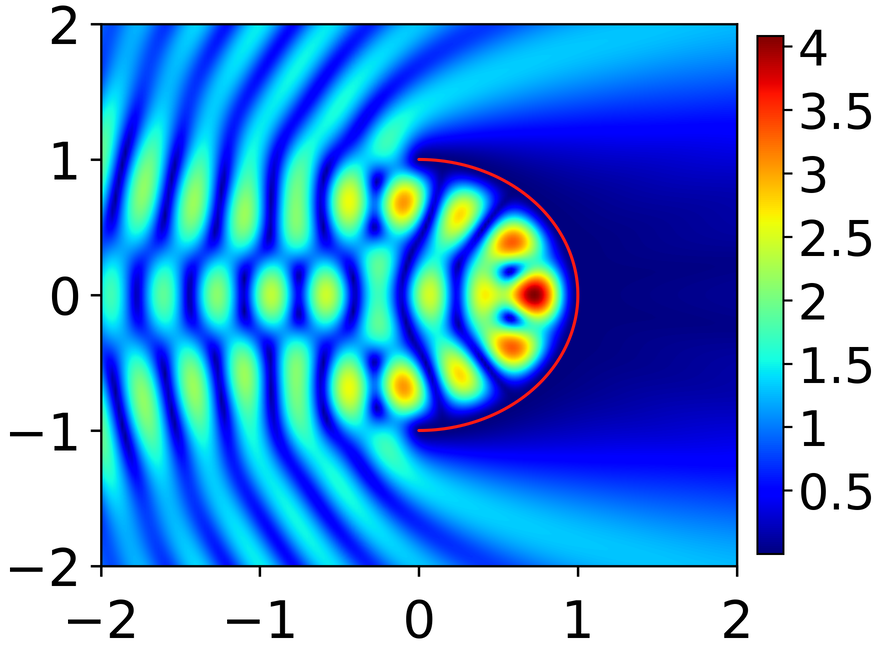} &
  \includegraphics[scale=0.17]{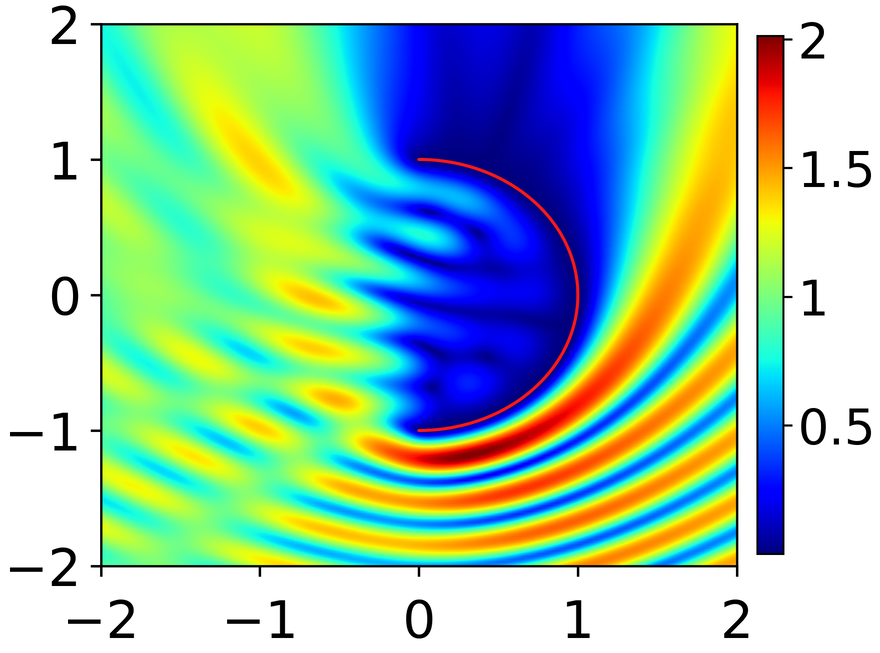} &
  \includegraphics[scale=0.17]{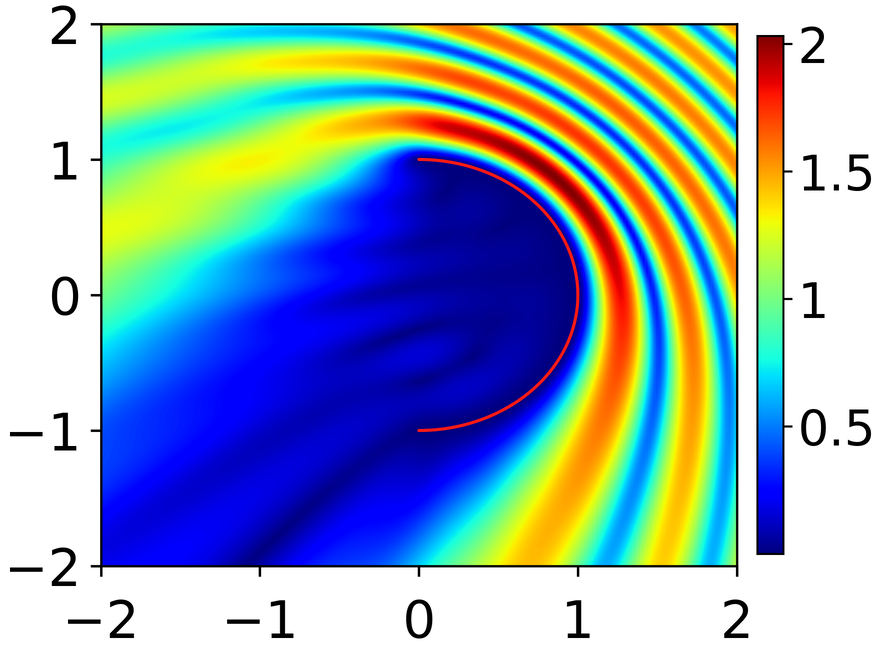} \\
  (d) $|u^{\mathrm{tot}}|$, $\theta_{\mathrm{inc}}=0$ &
  (e) $|u^{\mathrm{tot}}|$, $\theta_{\mathrm{inc}}=\frac{\pi}{2}$ &
    (f) $|u^{\mathrm{tot}}|$, $\theta_{\mathrm{inc}}=-\frac{3\pi}{4}$ 
\end{tabular}
  \caption{Example 1. Total-field magnitudes for the biharmonic wave scattering of a plane incidence with $k=10$: (a-c) flat strip and (d-f) semi-circle arc.}
  \label{fig:total-field-flat-semicircle-k10}
\end{figure}

\begin{figure}[htbp]
\centering
\begin{tabular}{ccc}
  \includegraphics[scale=0.17]{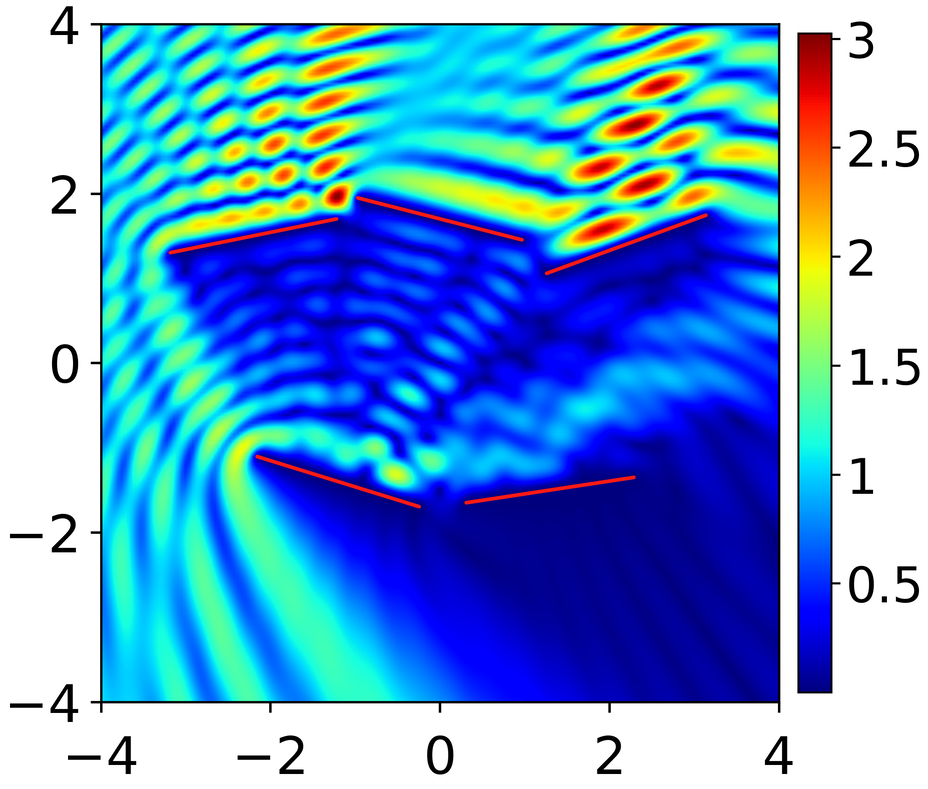} &
  \includegraphics[scale=0.17]{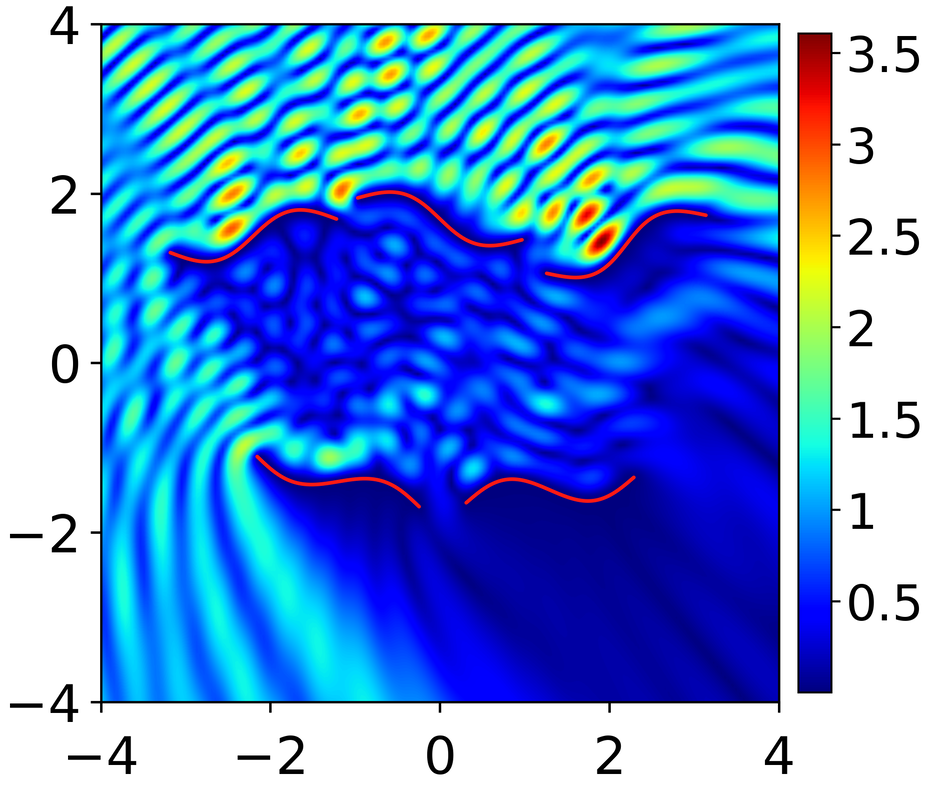} \\
  (a) flat strips & (b) Sinusoidal open arcs
\end{tabular}
\caption{Example 1. Total-field magnitudes for the biharmonic wave scattering of a plane incidence by multiple flat strips (a) or sinusoidal open arcs (b) with $k=10$ and $\theta_{\mathrm{inc}}=-\pi/4$.}
  \label{fig:five-cracks-line-vs-sine-k10}
\end{figure}

\textbf{Example 1.} In this example, we demonstrate the high accuracy of the proposed BIE method. Consider the scattering of an incident plane wave $u^{\mathrm{inc}}(\bm x)=e^{ik(\bm x,\bm d_{\mathrm{inc}})}$,
with $\bm d_{\mathrm{inc}}=(\cos\theta_{\mathrm{inc}},\,
\sin\theta_{\mathrm{inc}})^{\top}$ by a semi-circle arc $\Gamma$ parameterized by $\bm x=\bm x(t)=(\cos(\frac{\pi}{2}t),\sin(\frac{\pi}{2}t))^{\top},\,t\in[-1,1]$. In this case the boundary data is given by
\be
\label{bcplane}
u_D(\bm x)=-e^{ik(\bm x,\bm d_{\mathrm{inc}})},\quad
u_N(\bm x)=-ik(\bm d_{\mathrm{inc}},\bm n_{\bm x})
e^{ik(\bm x,\bm d_{\mathrm{inc}})}.
\en
Convergence of the relative near-field errors for different wavenumbers $k$ and different choices of numbers of discrete patches $M$ are presented in Figure~\ref{fig:semicircle-method-accuracy-four-cases}, where the reference solution is taken as the numerical solution obtained with 48 Chebyshev points per patch. The blue and green curves show the relative errors resulting from the proposed weighted BIE (\ref{weightedbie}) and the original BIE (\ref{bie1}) without edge-singularity terms and the results clearly illustrate the high accuracy of our new method. Comparable accuracy is maintained across the four wavenumbers
considered. The total fields $u^{\mathrm{tot}}=u+u^{\mathrm{inc}}$
corresponding to different geometries and incidence angles are shown in Figure~\ref{fig:total-field-flat-semicircle-k10} for flat strip $[-1,\,1]\times\{0\}$ and semi-circle, and Figure~\ref{fig:five-cracks-line-vs-sine-k10} for multiple flat strips or sinusoidal open arcs. 

\begin{table}[h!]
\centering
\caption{Example 2. Relative and absolute radial orders of the fitting for leading-order terms near the two endpoints.}
\label{tab:coefficients}
\setlength{\tabcolsep}{7pt}
\begin{tabular}{ccccc}
\hline
 & \multicolumn{2}{c}{near $\bm p_1$} & \multicolumn{2}{c}{near $\bm p_2$} \\
$r$ & $p_{\mathrm{abs}}$ & $p_{\mathrm{rel}}$
    & $p_{\mathrm{abs}}$ & $p_{\mathrm{rel}}$ \\
\hline
0.032 & --     & --     & --     & --     \\
0.016 & 1.9094 & 0.4089 & 1.9700 & 0.4906 \\
0.008 & 1.9688 & 0.4474 & 1.9862 & 0.4845 \\
0.004 & 1.9973 & 0.4762 & 2.0039 & 0.4957 \\
0.002 & 2.0281 & 0.5122 & 2.0248 & 0.5191 \\
\hline
\end{tabular}
\end{table}

\begin{figure}[htbp]
\centering
\normalsize
\captionsetup{font=normalsize}

\begin{tabular}{@{}c@{\hspace{0.02\linewidth}}c@{}}
  \includegraphics[width=0.3\linewidth]{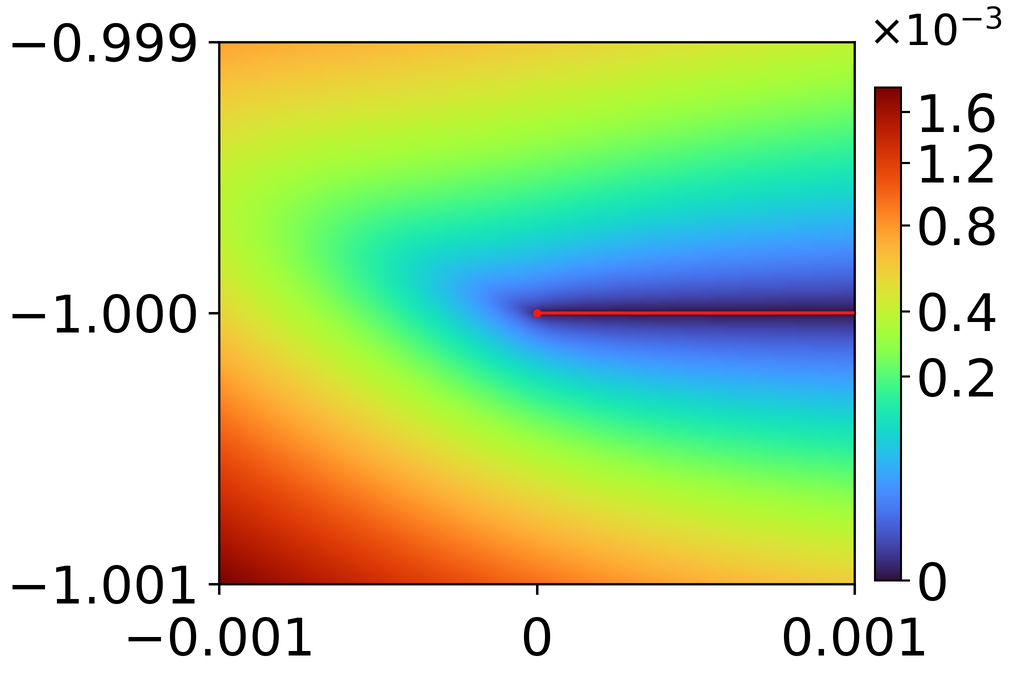} &
  \includegraphics[width=0.3\linewidth]{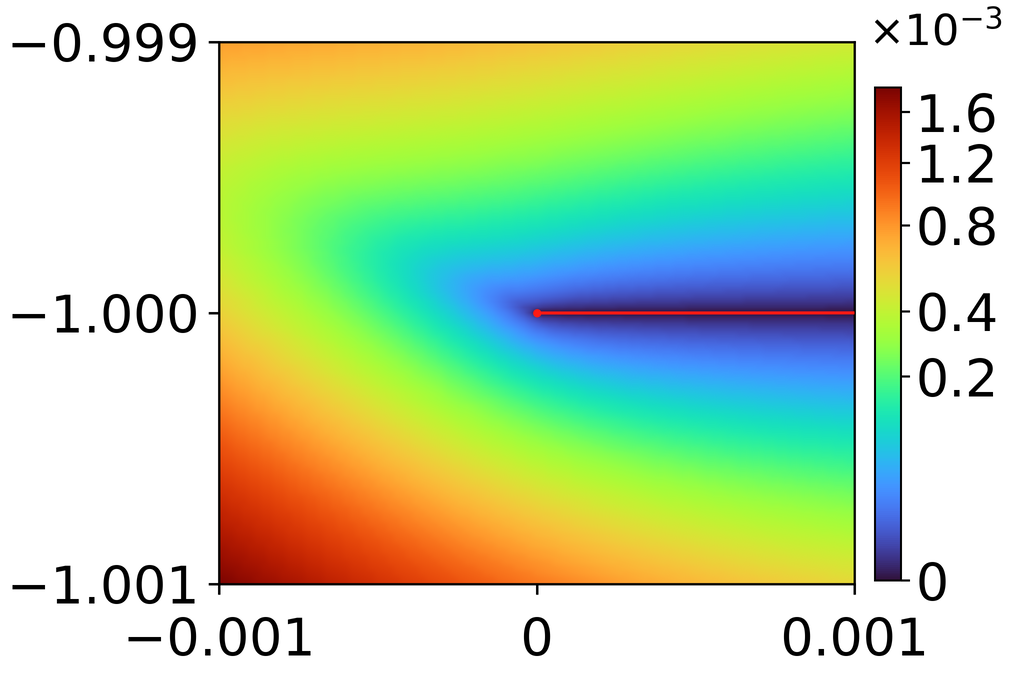} \\[2pt]
  (a) $|u_{\mathrm{num}}^{\mathrm{tot}}|$ near $\bm p_1$ &
  (b) $|\widehat u|$ near $\bm p_1$ \\[7pt]
    \includegraphics[width=0.3\linewidth]{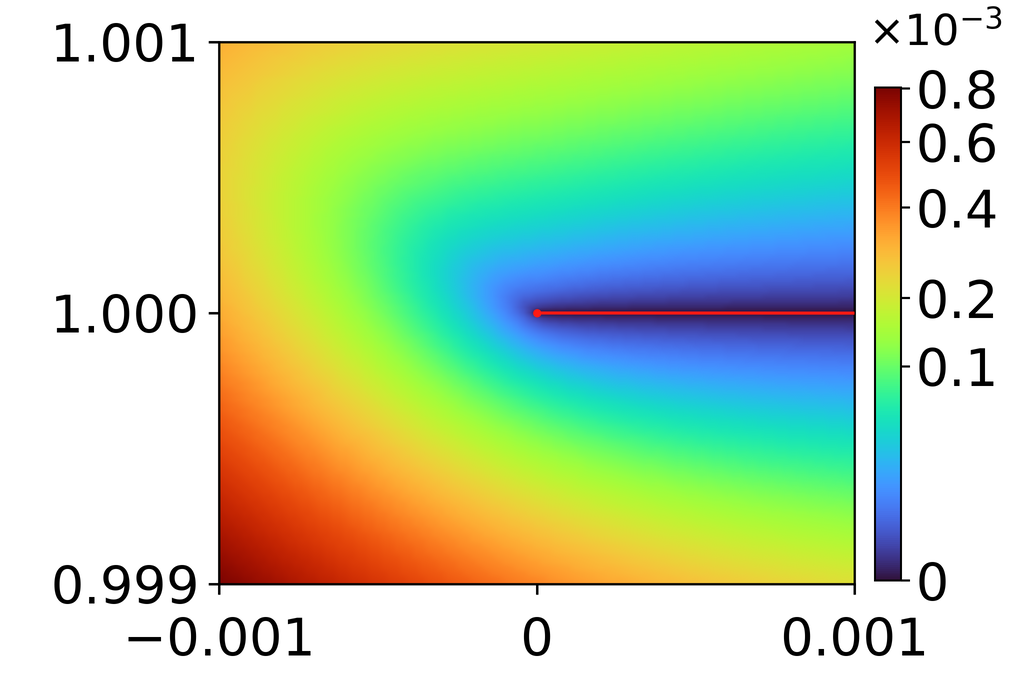} &
  \includegraphics[width=0.3\linewidth]{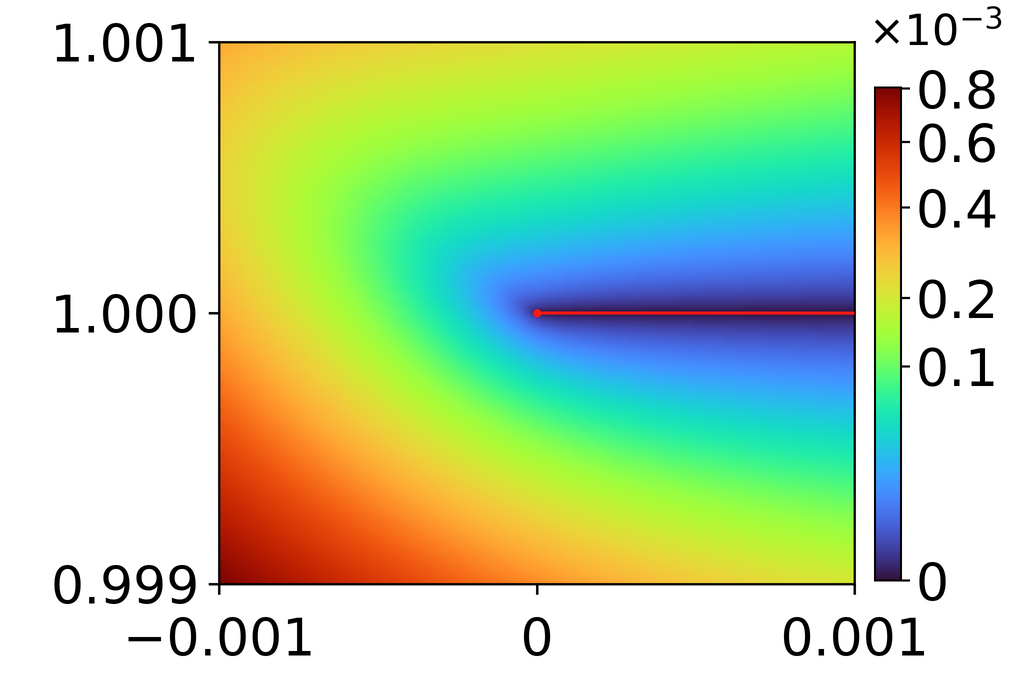} \\[2pt]
  (c) $|u_{\mathrm{num}}^{\mathrm{tot}}|$ near $\bm p_2$ &
  (d) $|\widehat u|$ near $\bm p_2$ 
\end{tabular}

\caption{Example 2. Magnitudes of the numerical total field $u_{\mathrm{num}}^{\mathrm{tot}}$ (a,c) and its fitting $\widehat u$ (b,d) near the endpoints of a
semi-circle arc for the biharmonic wave scattering of a plane incidence.}
\label{fig:endpoint-comparison}
\end{figure}

\textbf{Example 2.} We next numerically verify the leading-order asymptotic behavior of the total field established in Theorem~\ref{thm:total-singularity} by considering the same semi-circle arc in Example 1 and plane-wave incidence with angle $\theta_{\mathrm{inc}}=\pi/2$ and wavenumber $k=10$. The numerical total field $u_h$ is computed using five patches
with $N=48$ discretization points per patch. At either endpoint $\bm p_i=(0,y_i)^{\top}$, where $y_i=(-1)^i$,
introduce local polar coordinates by
$\bm x_i(r,\theta)=(-r\cos\theta,y_i-r\sin\theta)^{\top}$,
$r>0$,$-\pi<\theta<\pi,\, i=1,2$.
Here $r=|\bm x_i(r,\theta)-\bm p_i|$ is the distance from the endpoint,
and $\theta$ is measured counterclockwise from the negative
$x$-direction.
In the tangent half-line approximation, the two open-arc faces
correspond to the limits $\theta\to\pm\pi$. Near each endpoint, we approximate the total field
$u_{\mathrm{num}}^{\mathrm{tot}}(\bm x_i(r,\theta))$ by the leading-order term
in~(\ref{scaexpleading}), namely,
\[
\widehat u(r,\theta)
=
r^{3/2}\bigl[A\Psi_1(\theta)+B\Psi_2(\theta)\bigr],
\]
where the angular functions $\Psi_1$ and $\Psi_2$ are
defined in~(\ref{angularmodes}).
The two complex coefficients $A$ and $B$ are fitted
simultaneously to $30$ fitting points near each endpoint by solving
\[
(A,B)
=
\operatorname*{arg\,min}_{(a,b)\in\mathbb C^2}
\sum_{m=1}^{5}\sum_{\ell=1}^{6}
\left|
\frac{u_{\mathrm{num}}^{\mathrm{tot}}(\bm x_i(r_m,\theta_\ell))}{r_m^{3/2}}
-a\Phi_1(\theta_\ell)
-b\Phi_2(\theta_\ell)
\right|^2.
\]
Here, we choose the angles and radii
\[
\begin{aligned}
(\theta_1,\ldots,\theta_6)
&=
(-5\pi/6,-\pi/2,-\pi/6,\pi/6,\pi/2,5\pi/6),\\
(r_1,\ldots,r_5)
&=
(0.0002,0.0004,0.0006,0.0008,0.001).
\end{aligned}
\]
The corresponding fitting points are
\[
\bm x_i(r_m,\theta_\ell)
=
(-r_m\cos\theta_\ell,y_i-r_m\sin\theta_\ell)^{\top},
\quad
m=1,\ldots,5,\quad \ell=1,\ldots,6,\quad i=1,2.
\]
The two endpoints are fitted independently, and the endpoint
index $i$ is omitted from the notation for simplicity.

For each verification radius
$r\in\{0.032,0.016,0.008,0.004,0.002\}$,
we define the absolute and relative errors on the circle
centered at $\bm p_i$ by
\[
E_{\mathrm{abs}}(r)
=
\max_{\theta\in \Theta_{\mathrm{ver}}}
\left|
u_h(\bm x_i(r,\theta))-\widehat u(r,\theta)
\right|,
\qquad
E_{\mathrm{rel}}(r)
=
\frac{E_{\mathrm{abs}}(r)}
{\displaystyle\max_{\theta\in \Theta_{\mathrm{ver}}}
|u_h(\bm x_i(r,\theta))|},
\]
where $\Theta_{\mathrm{ver}}=\{-\pi+\frac{\pi}{40}
+\frac{j\pi}{20}\mid j=0,1,\ldots,39\}$.
Comparing the errors at successive radii $2r$ and $r$
gives the observed radial orders
\[
p_{\mathrm{abs}}(r)
=
\frac{
\log\!\bigl(E_{\mathrm{abs}}(2r)/E_{\mathrm{abs}}(r)\bigr)
}{\log 2},
\qquad
p_{\mathrm{rel}}(r)
=
\frac{
\log\!\bigl(E_{\mathrm{rel}}(2r)/E_{\mathrm{rel}}(r)\bigr)
}{\log 2}.
\]
The observed orders $p_{\mathrm{abs}}\approx 2$ and
$p_{\mathrm{rel}}\approx 1/2$ in Table~\ref{tab:coefficients}
are consistent with the asymptotic expansion~(\ref{scaexpleading}).
Figure~\ref{fig:endpoint-comparison} shows that the numerical
and fitted total fields agree closely in magnitude near
both endpoints.

\begin{figure}[htbp]
\centering
\begin{tabular}{ccc}
  \includegraphics[scale=0.2]{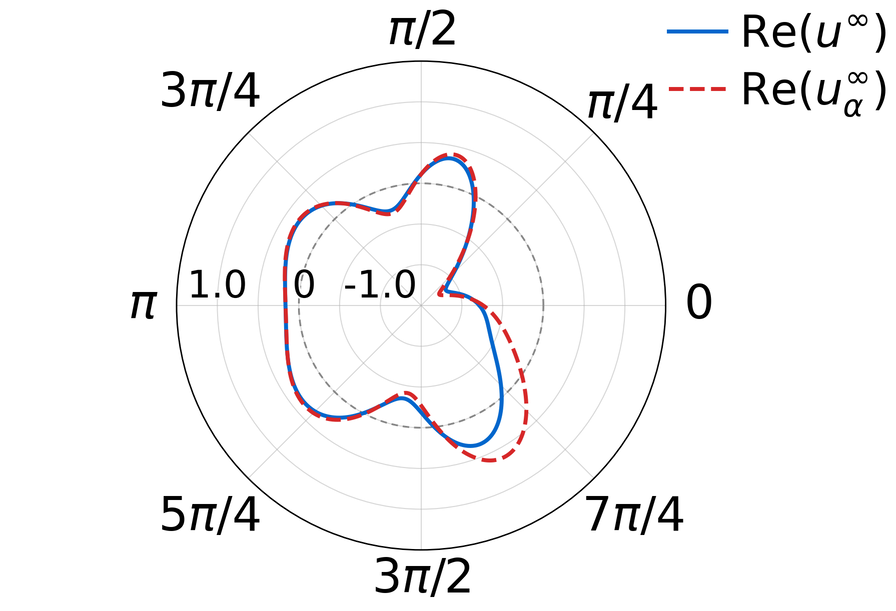} &
  \includegraphics[scale=0.2]{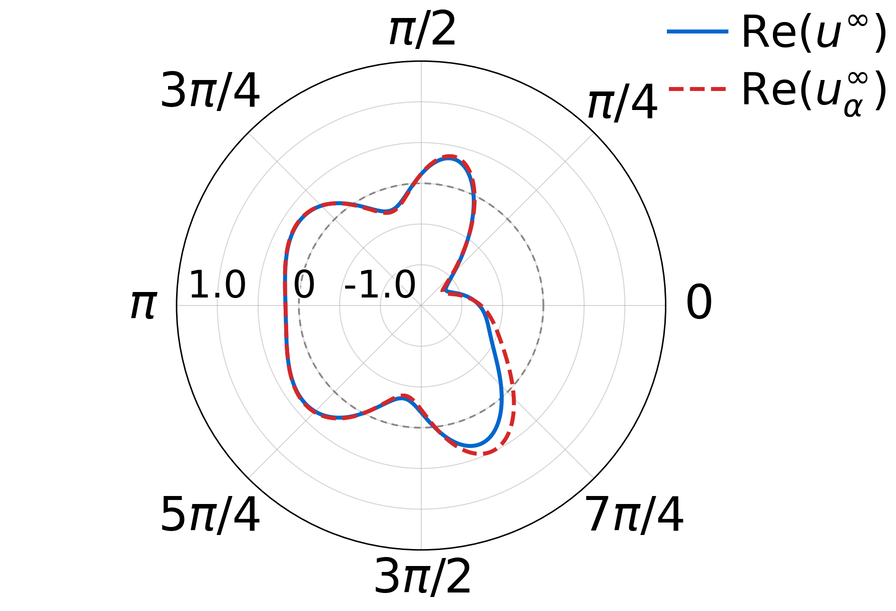} &
  \includegraphics[scale=0.2]{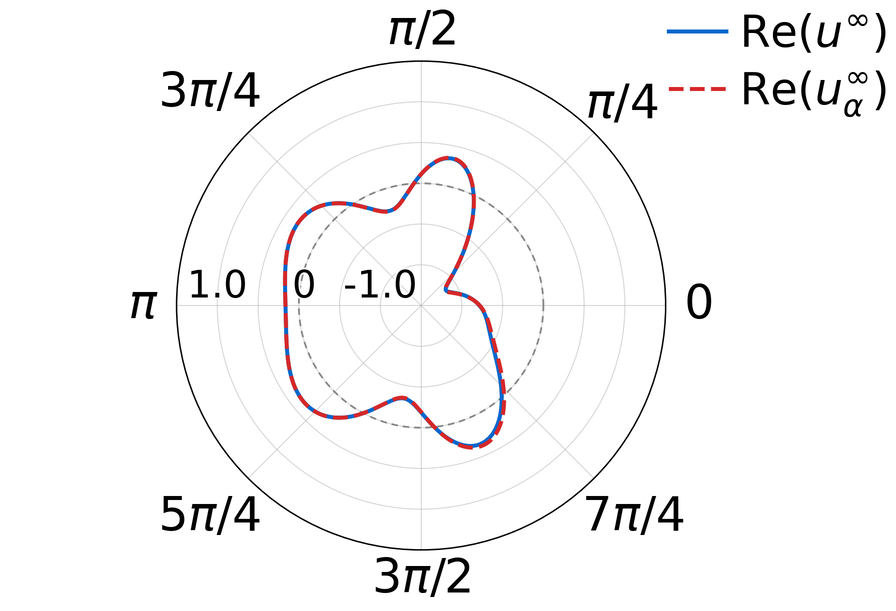}\\
  (a) $\alpha=0.1$ & (b) $\alpha=0.05$ & (c) $\alpha=0.01$ \\
  \includegraphics[scale=0.2]{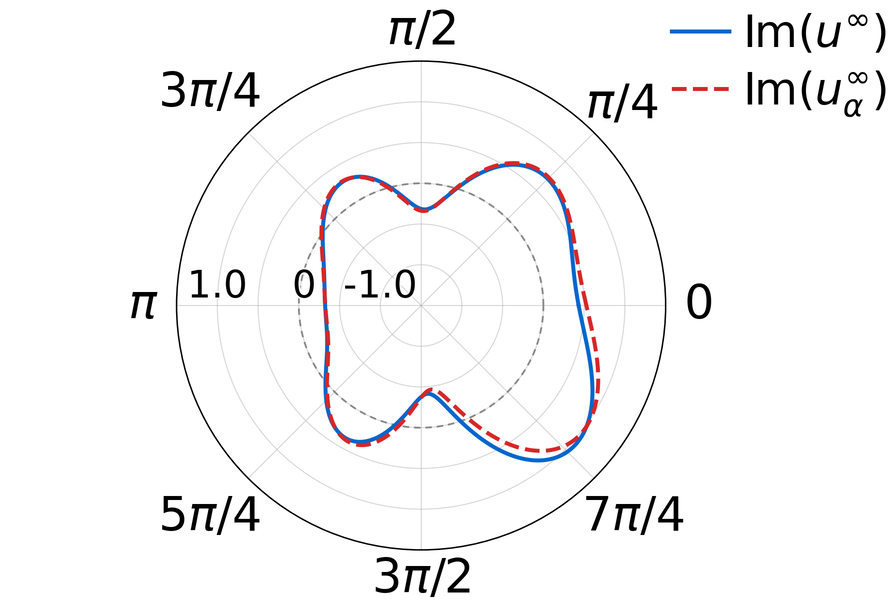} &
  \includegraphics[scale=0.2]{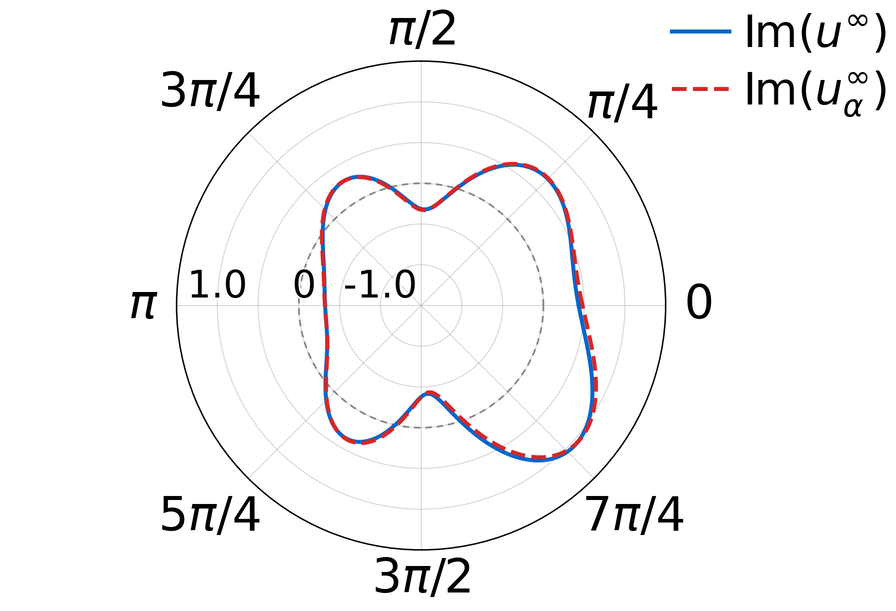} &
  \includegraphics[scale=0.2]{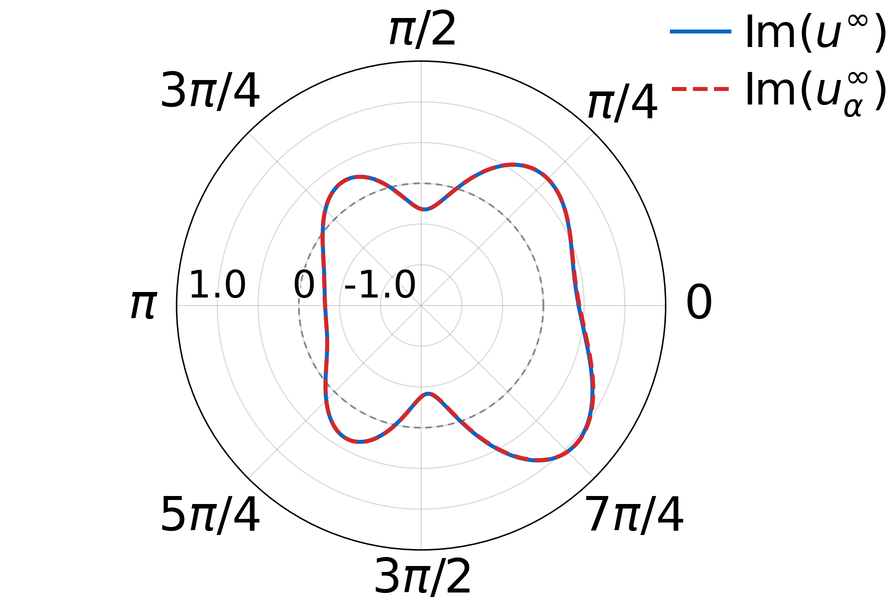} \\
  (d) $\alpha=0.1$ &
  (e) $\alpha=0.05$ &
  (f) $\alpha=0.01$ 
\end{tabular}
\caption{Example 3. Polar plots of the real (a-c) and imaginary (d-f) parts of the far-field patterns for the biharmonic wave scattering of a plane incidence by a flat strip (blue solid)
and ellipses with different thickness $\alpha$ (red dashed).}
  \label{fig:far-field-comparison}
\end{figure}

\textbf{Example 3.} The open-arc problem can be viewed as a limited case of the problem of scattering by a sufficiently thin bounded and impenetrable obstacle. This example study a test case in which the flat strip $\Gamma=[-1,\,1]\times\{0\}$ is viewed as the limit $\alpha\rightarrow 0$ of the family of ellipses $\Gamma_{\alpha}=\{ (x,y)^{\top}\mid \alpha^2 x^2+y^2 = \alpha^2\}$. Denote $\Omega_{\alpha}=\{ (x,y)^{\top}\mid \alpha^2 x^2+y^2 < \alpha^2\}$ and consider the solutions $u_{\alpha}$ of a sequence of scattering problems with increasingly thin elliptical obstacles 
\be
\label{appro}
\begin{cases}
\Delta^2 u_{\alpha}-k^4 u_{\alpha}=0
&\mbox{in}\quad \mathbb{R}^2\backslash\overline{\Omega_{\alpha}},\\
u_{\alpha}=u_D^{\alpha},\quad
\pa_{\bm n}u_{\alpha}=u_N^{\alpha}
&\mbox{on}\quad \Gamma_{\alpha},\\
r^{1/2}(\partial_r u_{\alpha}-ik u_{\alpha})\to 0
&\mbox{as}\quad r=|\bm x|\to\infty,\\
r^{1/2}(\partial_r\Delta u_{\alpha}-ik\Delta u_{\alpha})\to 0
&\mbox{as}\quad r=|\bm x|\to\infty,
\end{cases}
\en
under the plane incidence with $\theta_{\mathrm{inc}}=\pi/6$ and $k=5$. For each $\alpha=0.1,0.05,0.01$, the relative near-field
errors resulting from the Nystr\"om-type BIE solver developed in \cite{DL24} are displayed in Table~\ref{tab:ellipse-self-convergence} which shows that a larger number of degree of freedoms is required to achieve high accuracy for a smaller thickness $\alpha$. Denote by $u^\infty$ the corresponding far-field pattern of the scattered field $u$ which can represented as
{\small\ben
\label{open-far-field}
\begin{aligned}
u^\infty(\hat{\bm x})
=&\rho\Bigg\{
\sum_{\ell=1}^{2}(-1)^{\ell}
\int_{\Gamma_\ell}
\frac{e^{-ik\hat{\bm x}\cdot\bm y}}{w_\ell(\bm y)}
\Big[
\partial_{\bm t_{\bm y}}\varphi_{1,\ell}(\bm y)
-ik(\hat{\bm x}\cdot\bm t_{\bm y})
\varphi_{1,\ell}(\bm y)
\Big]\,ds_{\bm y}\\
+&\sum_{\ell=1}^{2}
\frac{e^{-ik\hat{\bm x}\cdot\bm a_\ell}
\varphi_{1,\ell}(\bm a_\ell)}{w_\ell(\bm a_\ell)}
+\int_{\Gamma_0}
e^{-ik\hat{\bm x}\cdot\bm y}
\varphi_{1,0}(\bm y)\,ds_{\bm y}
-ik\int_{\Gamma}
e^{-ik\hat{\bm x}\cdot\bm y}
(\hat{\bm x}\cdot\bm n_{\bm y})
\frac{\varphi_2(\bm y)}{w(\bm y)}
\,ds_{\bm y}
\Bigg\},
\end{aligned}
\enn }%
where $\hat{\bm x}={\bm x}/{|\bm x|}$ and $\rho=e^{i\pi/4}/\sqrt{32k^5\pi}$. The far-field pattern $u_\alpha^\infty$ of the scattered field $u_\alpha$ for the closed-curve problem (\ref{appro}) is given in \cite[Section 3]{DL24}. Comparison of these two far-field patterns presented in Figure~\ref{fig:far-field-comparison} clearly shows that the closed-curve and open-arc solutions are quite close to each other for small values of $\alpha$.

\begin{table}[htbp]
\centering
\caption{Example 3. Relative errors of the method in \cite{DL24} for the biharmonic wave scattering of a plane incidence by ellipses with different thickness $\alpha$.} 
  \label{tab:ellipse-self-convergence}

  \begin{tabular}{ccccc}
    \hline
    $\alpha$
    & $N=128$
    & $N=256$
    & $N=512$
    & $N=1024$ \\
    \hline

    $0.1$
    & $2.149\times10^{-12}$
    & $2.048\times10^{-12}$
    & $2.097\times10^{-12}$
    & $2.230\times10^{-12}$ \\

    $0.05$
    & $1.497\times10^{-7}$
    & $6.647\times10^{-12}$
    & $4.266\times10^{-12}$
    & $5.133\times10^{-12}$ \\

    $0.01$
    & $1.368\times10^{0}$
    & $6.645\times10^{-1}$
    & $4.723\times10^{-4}$
    & $3.301\times10^{-11}$ \\

    \hline
  \end{tabular}
\end{table}

\section{Conclusion and future work}
\label{sec:6}
This work developed a novel highly accurate BIE method for solving the Dirichlet problem of biharmonic wave scattering by an open arc. Based on the techniques of pseudodifferential operators, well-posedness of the derived first-kind Fredholm BIE system was derived and asymptotic expansions of certain edge singularities of the unknown density functions, which relate to the jumps of fields crossing the arc, in distribution sense were established. In light of the newly derived edge singularities, a weighted BIE system was proposed and the two-dimensional version of Chebyshev-based rectangular-polar solver was utilized to achieve numerical implementation. Numerical experiments verified our theoretical results and demonstrated the high accuracy of the the method. Further important extensions which will be left for future work including analysis of the BIE method for biharmonic open-arc problems with more challenging mixed (supported plate) or Neumann (free plate) boundary conditions as well as constructing efficient Calder\'on-type preconditioner. 

\section*{Acknowledgments}
This work is partially supported by the Strategic Priority Research Program of the Chinese Academy of Sciences (XDB0640000), National Key R\&D Program of China (2024YFA1016000) and Beijing Natural Science Foundation (JR26005).

\appendix
\section{Proof of Theorem~\ref{main}}
\label{sec:appendixA}

We proceed
by induction on $K$. For any $M\in\mathbb N_0$, consider the expansions
\ben
\bm a(x,\xi)=\sum_{j=0}^{M}\bm a_j(x,\xi)
+\bm a_{\mathrm{rem},M+1}(x,\xi),\qquad
\bm a^\infty(\xi)=\sum_{j=0}^{M}\bm a_j^\infty(\xi)
+\bm a^\infty_{\mathrm{rem},M+1}(\xi),
\enn
where $\bm a_j^\infty$ denotes the homogeneous component
of $\bm a^\infty$ with the same entrywise degrees as
$\bm a_j$. By the Taylor expansion of the powers of $\xi^2+1$
at infinity, we have
$\bm a_0^\infty(\xi)=\bm a_0(0,\xi)$,
and the homogeneous components $\bm a_j^\infty$
also satisfy the parity condition~(\ref{pair-condition}).
The $(2,2)$-entries of both remainders are of order $-M-2$,
while the other entries are of order $-M-4$. Consequently,
the corresponding pseudodifferential operators are continuous
from $\mathbb H_\infty^{(s-3/2,s-1/2)}(\mathbb R)^2$ to
$\mathbb H_\infty^{(s+5/2+M,s+3/2+M)}(\mathbb R)^2$
for all $s\in\mathbb R$, by the same argument as in
Lemma~\ref{lem:boundness}\,(1).

For $K=1$, we rewrite~(\ref{psde2}) as
\be
\label{prinpde}
\bm p_+\bm A^\infty\bm\phi=\bm g^\infty,\qquad
\bm g^\infty=\bm g-\bm p_+
[\widetilde{\bm A}-\bm A^\infty]\bm\phi.
\en
Taking $M=0$ in the above expansions and applying
Lemma~\ref{lem:boundness}\,(2) to
$\bm a_0(x,\xi)-\bm a_{0,0}(x,\xi)$, we obtain
\ben
\bm g^\infty\in
\mathbb H_\infty^{(5/2,3/2)}(\mathbb R_+)^2.
\enn
The assertion for $K=1$ then follows from
Lemma~\ref{lem:prin}.

Suppose that~(\ref{expan4}) holds for $K=M$, i.e.,
\be
\label{induction}
\bm\phi=\sum_{k=0}^{M-1}\mathbb T_k\bm\phi_k
+\bm\phi_{\mathrm{rem},M},\qquad
\bm\phi_{\mathrm{rem},M}\in
\widetilde{\mathbb H}_\infty^{(-3/2+M,-1/2+M)}
(\mathbb R_+)^2.
\en
For $K=M+1$, it follows from~(\ref{formulaif}) that
\ben
\mathscr F[\phi_{k1}](\xi)=c_{k1}(\xi+i)^{1/2-k},
\qquad
\mathscr F[\phi_{k2}](\xi)=c_{k2}(\xi+i)^{-1/2-k},
\enn
with some constants $c_{k1},c_{k2}$. Hence
$\mathbb T_k\bm\phi_k\in
\widetilde{\mathbb H}_\infty^{(-3/2+k,-1/2+k)}
(\mathbb R_+)^2$.
Substituting~(\ref{induction}) into~(\ref{prinpde}) and using
Lemma~\ref{lem:boundness}, we obtain
\be
\label{grem1}
\bm g^\infty=\bm g_{\mathrm{rem},M+1}^{1}
-\bm p_+\sum_{k=0}^{M-1}\sum_{j=0}^{M-k}
[\bm a_j(x,D)-\bm a_j^\infty(D)]
\mathbb T_k\bm\phi_k,
\en
where
$\bm g_{\mathrm{rem},M+1}^{1}\in
\mathbb H_\infty^{(5/2+M,3/2+M)}(\mathbb R_+)^2$.

We now apply the Taylor expansion~(\ref{expan10}) with
$M+1-k$ terms to each $\bm a_j(x,\xi)$ in~(\ref{grem1}).
By Lemma~\ref{lem:boundness}\,(2), the corresponding
Taylor remainders acting on $\mathbb T_k\bm\phi_k$
belong to
$\mathbb H_\infty^{(5/2+M,3/2+M)}(\mathbb R)^2$.
Moreover, as multiplication by $x^l$ maps
$H_\infty^s(\mathbb R)$ continuously into
$H_\infty^{s+l}(\mathbb R)$, all terms with
$j+l+k\geq M+1$ can be absorbed into the remainder.
Thus,
\be
\label{grem2}
\begin{aligned}
\bm g^\infty
&=\bm g_{\mathrm{rem},M+1}^{2}-\bm p_+\bm h,\\
\bm h
&=\sum_{k=0}^{M-1}
\sum_{\substack{j,l\geq0\\1\leq j+l\leq M-k}}
\bm b_{j,l}(x,D)\mathbb T_k\bm\phi_k,
\end{aligned}
\en
where
$\bm g_{\mathrm{rem},M+1}^{2}\in
\mathbb H_\infty^{(5/2+M,3/2+M)}(\mathbb R_+)^2$
and
\ben
\bm b_{j,l}(x,\xi)
=\bm a_{j,l}(x,\xi)-\delta_{l0}\bm a_j^\infty(\xi).
\enn
By~(\ref{expan3}), we have
\be
\label{equiv}
\bm\phi=
(\bm p_+\bm A^\infty)^{-1}
\bm g_{\mathrm{rem},M+1}^{2}
-[\bm a_+^\infty(D)]^{-1}\bm\Pi_+
[\bm a_-^\infty(D)]^{-1}\bm h.
\en

We next consider the expansion of
$[\bm a_-^\infty(D)]^{-1}\bm h$.
We first examine its first component.
In view of~(\ref{pair-condition}), (\ref{decom}) and
(\ref{formulaif}), its Fourier transform is a finite linear
combination of terms of the form
\be
\label{express1}
(\xi-i)^{3/2}\pa_\xi^l
\left[\xi^{-j}|\xi|^{-3}(\xi+i)^{1/2-k}\right],
\en
where we have used the identity
$\phi_{k2}=\phi_{k+1,1}$ to include the contributions
from the off-diagonal entries. For sufficiently large $|\xi|$, applying the Leibniz rule
to~(\ref{express1}) gives
\begin{align*}
&(\xi-i)^{3/2}\pa_\xi^l
\left[\xi^{-j}|\xi|^{-3}(\xi+i)^{1/2-k}\right]\\
&\quad=\sum_{m=0}^{l}C_m
(\xi-i)^{3/2}(\xi+i)^{1/2-k-m}
|\xi|^{-3}\xi^{-j-l+m}\\
&\quad=\sum_{m=0}^{l}C_m
(1+\xi^{-2})^{3/2}(\xi+i)^{-1-k-m}\xi^{-j-l+m},
\end{align*}
with some constants $C_m$.
Setting $z=(\xi+i)^{-1}$ and observing that
$\xi^{-1}=z/(1-iz)$, the last expression is analytic
near $z=0$ and vanishes to order at least $1+k+j+l$.
Consequently, its Taylor expansion at $z=0$ yields
\be
\label{express2}
(\xi-i)^{3/2}\pa_\xi^l
\left[\xi^{-j}|\xi|^{-3}(\xi+i)^{1/2-k}\right]
=\sum_{n=1}^{M}D_n(\xi+i)^{-n-1}+r_M(\xi),
\en
where $D_n$ are constants and
$r_M\in\mathcal S^{-M-2}(\mathbb R)$.
Consequently, $\mathscr F^{-1}[r_M]\in H_\infty^{M+1}(\mathbb R)$.

The second component can be treated analogously.
Indeed, the terms involving $|\xi|^{-3}$ contain an
additional factor $(\xi-i)^{-1}$ compared with
(\ref{express1}), while those involving $|\xi|^{-1}$
can be handled by replacing $3/2$, $-3$ and $1/2-k$
in~(\ref{express1}) with $1/2$, $-1$ and $-1/2-k$,
respectively.
Collecting the above terms, we obtain
\be
\label{express3}
[\bm a_-^\infty(D)]^{-1}\bm h
=\sum_{n=1}^{M}\mathscr F^{-1}
\left[(\xi+i)^{-n-1}\bm D_n\right]
+\bm h_{\mathrm{rem},M+1},
\en
where $\bm D_n$ are constant vectors and
$\bm h_{\mathrm{rem},M+1}\in
\mathbb H_\infty^{(M+1,M+1)}(\mathbb R)^2$.

As the inverse Fourier transforms of $(\xi+i)^{-n-1}$
are supported in $\overline{\mathbb R_+}$, the projection
$\bm\Pi_+$ leaves the first $M$ terms in~(\ref{express3})
unchanged. From~(\ref{decom}) and~(\ref{formulaif}),
we obtain
\ben
[\bm a_+^\infty(D)]^{-1}
\mathscr F^{-1}\left[(\xi+i)^{-n-1}\bm D_n\right]
=\mathbb T'_n\bm\phi_n,
\enn
where $\mathbb T'_n$ are constant upper triangular matrices.

Finally, substituting~(\ref{express3}) into~(\ref{equiv})
and using~(\ref{expan3}), we have
\ben
\bm\phi=-\sum_{n=1}^{M}\mathbb T'_n\bm\phi_n
+(\bm p_+\bm A^\infty)^{-1}
\bm g_{\mathrm{rem},M+1}^{3},
\enn
where
\ben
\bm g_{\mathrm{rem},M+1}^{3}
=\bm g_{\mathrm{rem},M+1}^{2}
-\bm p_+\bm a_-^\infty(D)\bm h_{\mathrm{rem},M+1}
\in\mathbb H_\infty^{(5/2+M,3/2+M)}(\mathbb R_+)^2.
\enn
Applying Lemma~\ref{lem:prin} with $K=M+1$ and collecting
the coefficients of $\bm\phi_0,\ldots,\bm\phi_M$,
we finally obtain
\ben
\bm\phi=\sum_{k=0}^{M}\mathbb T_k\bm\phi_k
+\bm\phi_{\mathrm{rem},M+1},\qquad
\bm\phi_{\mathrm{rem},M+1}\in
\widetilde{\mathbb H}_\infty^{(-1/2+M,1/2+M)}
(\mathbb R_+)^2,
\enn
where $\mathbb T_k$ are constant upper triangular matrices.
This completes the induction.

  \end{document}